\documentclass[11pt,letterpaper]{article}
\usepackage[T1]{fontenc}
\usepackage{amsmath,amssymb,amsthm,mathpazo}
\usepackage[letterpaper,left=1in,right=1in,top=1in,bottom=1in]{geometry}
\usepackage{float,setspace}
\usepackage{fancyhdr}
\usepackage{microtype,booktabs,graphicx,caption,placeins,needspace}
\usepackage[round,authoryear]{natbib}
\usepackage[hidelinks]{hyperref}
\hypersetup{pdftitle={Adaptive Sampling and Minimax Inference for Quantum Link Fidelity Across Sessions},pdfauthor={Xiang Wang, Kexuan Li, and Lingli Yang}}
\newcommand{\manuscriptspacing}{1.5}
\newcommand{\E}{\mathbb E}
\newcommand{\Prob}{\mathbb P}
\newcommand{\R}{\mathbb R}
\newcommand{\ind}{\mathbf 1}
\newcommand{\G}{\mathcal G}
\newcommand{\cL}{\mathcal L}
\newcommand{\cH}{\mathcal H}
\newcommand{\cD}{\mathcal D}
\newcommand{\KL}{\operatorname{KL}}

\newcommand{\Bin}{\operatorname{Bin}}
\newcommand{\var}{\operatorname{Var}}
\newcommand{\tr}{\operatorname{tr}}
\newcommand{\prj}{\operatorname{pr}}
\newcommand{\dd}{\,\mathrm d}
\newcommand{\eqn}[1]{(\ref{#1})}
\newtheorem{theorem}{Theorem}
\newtheorem{prop}{Proposition}
\newtheorem{lemma}{Lemma}
\newtheorem{cor}{Corollary}

\fancypagestyle{titleheader}{\fancyhf{}\fancyhead[C]{\small Submitted to the Annals of Statistics}}
\begin{document}
\begin{titlepage}
\thispagestyle{titleheader}
\begin{singlespace}

\centering

\vspace*{0.45in}

{\LARGE\bfseries
Adaptive Sampling and Minimax Inference\\[5pt]
for Quantum Link Fidelity Across Sessions\par}

\vspace{0.4in}

{\large
Xiang Wang$^{1}$,
Kexuan Li$^{2,*}$,
and Lingli Yang$^{3}$\par}

\vspace{0.2in}

{\normalsize
$^{1}$Shanxi University, Taiyuan, China\\[5pt]
$^{2}$Bristol Myers Squibb, Cambridge, MA, USA\\[5pt]
$^{3}$ Takeda, Cambridge, MA, USA}

\vspace{0.15in}

{\small
$^{*}$Corresponding author:
\href{mailto:kexuan.li.77@gmail.com}
{kexuan.li.77@gmail.com}\par}

\vspace{0.35in}

\begin{abstract}
We study the allocation of a fixed budget of Bernoulli trials to estimate a binomial mixing distribution at a threshold. A motivating example is the fraction of sessions in which a quantum link falls short of a fidelity requirement. If a group must be completed before its outcomes become available, the optimal allocation depends on the amount of probability near the threshold. We construct a design that learns this allocation from earlier groups and attains the minimax rates for both root mean squared error and expected interval length. The interval has finite sample coverage for every mixing distribution. Fixing the allocation before observing any groups incurs a logarithmic loss in effective budget for uniform adaptation over a range of margin exponents. Allowing further sampling within a group changes the minimax rate. When the mass within distance $u$ of the threshold is at most $Cu^\beta$, the critical exponent for the parametric rate decreases from two to one. We establish matching lower bounds under both sampling rules and derive an allocation that minimizes a criterion for expected interval length.
\end{abstract}

\vspace{0.1in}


\vfill

\end{singlespace}
\end{titlepage}

\section{Introduction}

Consider two sources that prepare pairs of particles for transmission over a quantum link. The sources are recalibrated between periods of stable operation, and an application requires a fidelity of at least $0.80$ with respect to a specified target state. The first source operates at fidelity $0.74$ in a quarter of the periods and $0.90$ in the remainder. The second operates at $0.86$ throughout. Although their mean fidelities agree, the first source falls short of the requirement in one period out of four and the second always meets it. Whether the difference can be detected depends on how the pairs are sampled. If only one pair is observed per period, there are physically admissible preparations for which the two sources give exactly the same distribution of observations, even if all the pairs collected are measured jointly. To estimate how frequently the requirement is met, the experimenter must sample several periods and make repeated measurements on separate pairs prepared within the same period.

The same allocation problem arises more generally when measurements can be repeated on the same unit at a cost. Write $p_i$ for an unobserved probability associated with unit $i$, and let $K_i$ be the number of successes in $m_i$ conditionally independent Bernoulli trials. If $H$ denotes the population distribution of $p_i$, the parameter of interest is $H(t-)=\Prob(p_i<t)$ at an interior point $t$. In quantum link monitoring, the unit is a session during which the preparation is held fixed, and an appropriate measurement makes $p_i$ a known affine function of the fidelity. Sampling more sessions improves precision for a population proportion, while increasing the number of pairs measured in a session improves the precision with which its fidelity is known. The two sources of variation enter the problem quite differently. With a common replication count $m$, the empirical proportion of groups for which $K_i/m<t$ estimates the expectation of a polynomial of degree $m$ in $p_i$. No increase in the number of groups removes the difference between this expectation and $H(t-)$.

An experimenter who must commit to a block of measurements before receiving any outcomes can still use the results from one block to decide how large the next should be. This distinction is material when operating conditions change between blocks. For example, the two ends of a quantum link can agree on a schedule of measurements, store outcomes locally, and form the paired records only after the source has been recalibrated. A request for additional pairs then samples a different preparation. The same restriction arises when the results of a batch of assays arrive after the specimens have been discarded. In either case information from a small count near the threshold is useful in planning the rest of the experiment, although the particular unit that produced the count is no longer available. If the records can be combined immediately and the preparation remains stable, the experimenter has the further option of continuing the current group. We study both sampling rules with a bound on the total number of trials that holds on every realization.

Our principal findings concern the value of these two opportunities to change the design. Suppose that the fraction of groups within distance $u$ of the threshold is at most $Cu^\beta$. With completed groups, a single allocation learned from earlier groups attains the minimax rates for both estimation error and expected confidence interval length without knowing either margin parameter. Requiring an allocation to be fixed before any data are collected incurs a logarithmic loss in effective sample size for uniform adaptation over an interval of exponents below two. Allowing decisions within a group changes the minimax rate itself. For instance, when the density can have a jump at the threshold, the root mean squared error on the class with $\beta=1$ is of order $B^{-1/3}$ with completed groups and $B^{-1/2}\log B$ with continued sampling, where $B$ is the number of available trials. These comparisons concern all estimators in the respective experiments. In particular, the logarithms at the two critical exponents persist under arbitrary choices of the statistic computed from the observations.

The empirical distribution of noisy estimates of latent parameters has a long history in statistics and econometrics. \citet{jochmans} analyze the leading bias of the empirical distribution of noisy draws as the noise decreases. For binomial data \citet{vinayak} study estimation of the mixing distribution in Wasserstein distance and \citet{basu} construct confidence intervals for its distribution function and quantiles with possibly unequal numbers of trials. In a related multiple testing problem, \citet{brennan} obtain a simultaneous lower bound on the fraction of effects exceeding a threshold by minimizing the tail probability over mixing laws compatible with the empirical distribution. Other approaches to inference on functionals of a mixing distribution arise in nonparametric empirical Bayes analysis \citep{ignatiadis}. Here we fix a single threshold and choose how much information to collect on each group. Because moving mass across the threshold can change the parameter by the full amount moved at arbitrarily small transportation cost, we impose a restriction on mass locally and allow the distribution to be arbitrary elsewhere.

The allocation question has close precedents in nested simulation. \citet{gordy} study how to distribute a computational budget between outer scenarios and conditional simulations. \citet{broadie} allocate further inner draws sequentially across scenarios to estimate a loss probability. A scenario with an estimated loss close to the threshold may then receive additional simulation effort. \citet{gileshaji} and \citet{haji} develop adaptive refinement in multilevel estimation of probabilities. Related questions about repeated sampling of individual coins or arms occur in \citet{lee} and \citet{wang}. Our comparison makes explicit the effect of losing access to a group upon seeing its count. On the lower bound side, information is concentrated at particular replication counts when the group size has to be chosen in advance. For a group that remains available the relevant bound is instead on the conditional information in the next trial after an arbitrary history of that group.

The estimators use the multilevel representation of an expectation and its allocation principle \citep{giles}, together with product inequalities for bounded observations \citep{waudby}. The construction for completed groups uses waiting times for counts near the threshold to choose both the largest replication count and the numbers of groups to measure. The budget stops the pilot, and the analysis accounts for the resulting selection of completed waiting times. A pair of binomial statistics bounds the conditional mean error at the last replication count in either direction. The bounds give coverage conditional on the pilot even at distributions with a threshold atom. We derive a joint choice of the replication allocation and the parameter in the product inequality, and study how the width of the interval depends on the two sides of the mixing distribution. The lower bounds use simultaneous perturbations at several distances from the threshold to distinguish the cost of learning a design from the intrinsic difficulty of estimating the target.

The application to quantum networks specifies an observation model for this analysis. A preparation can be characterized by tomography or by direct estimation and verification of its fidelity \citep{cai,zhu,seshadri}. Recent work also treats the time average of nonidentically prepared states \citep{zambrano} and the information about ensembles available from their moments \citep{yao}. Here the parameter is the proportion of operating periods falling below a fidelity requirement, conditional on delivery of the systems. This is one aspect of performance alongside delivery rates and other network characteristics \citep{rfc,helsen}. A comparison of experiments in Section~\ref{sec:quantum} connects the binomial model to specific measurements on a link. The numerical studies use simulated observations throughout.

\section{The statistical experiment and minimax rates}\label{sec:model}

\subsection{Sampling independent groups}

Let $p_1,p_2,\ldots$ be independent draws from a distribution $H$ on $[0,1]$. Before drawing $p_i$ the investigator either stops or specifies a positive integer $m_i$ using the previous counts and auxiliary randomization independent of the source. Conditional on the past, $p_i$ and $m_i$, the next observation has the binomial distribution with parameters $m_i$ and $p_i$. If $N$ groups are sampled, we require $\sum_{i=1}^N m_i\le B$ almost surely under every law. At a request of size $m$ the conditional probability of observing $k$ successes is therefore
\begin{equation}\label{eq:mixture}
 P_{H,m}(k)=\int_0^1 b_{mk}(p)\dd H(p),\qquad
 b_{mk}(p)=\binom{m}{k}p^k(1-p)^{m-k},\qquad k=0,\ldots,m.
\end{equation}
The individual bits within a completed group provide no additional information, since given their sum their order is uniform. The parameter
\begin{equation}\label{eq:theta}
 \theta=H(t-)=\int_0^1 \ind\{p<t\}\dd H(p),\qquad 0<t<1,
\end{equation}
gives every group the same population weight. The distinction between $H(t-)$ and $H(t)$ will matter for the coverage assertion, which includes arbitrary mixing distributions.

Two elementary properties of \eqn{eq:mixture} help explain why the allocation is part of the inference problem. First, a sample consisting entirely of groups of size one identifies $\int p\dd H(p)$ and nothing further about $H$. At size two one can recover $\int p^2\dd H(p)$ from the probability of two successes. More generally, the factorial moments of a count of size $m$ recover the first $m$ moments of $H$. Second, an observation of size $2m$ contains an observation of size $m$ with the same latent probability, obtained by selecting a random half of the trials. Thus there is a direct comparison available between two successive replication counts even though a completed group cannot be enlarged. The first property will give a restriction on identification, and the second permits estimation of small differences in expectations at a cost that would be substantially larger if the differences were formed from independent groups.

For $C>0$, $\beta>0$ and $0<u_0<\min(t,1-t)$, write
\begin{equation}\label{eq:margin}
 \cH_\beta(C,u_0)=
 \{H:\Prob_H(|p-t|\le u)\le Cu^\beta,\quad 0<u\le u_0\}.
\end{equation}
We suppress $C,u_0$ when they are fixed. The condition with $\beta=1$ includes densities bounded in a neighborhood of $t$, with no requirement that the left and right limits agree. A density vanishing linearly on both sides satisfies the condition with $\beta=2$. Atoms away from $t$ are allowed, and a gap around $t$ is compatible with every exponent after adjustment of the constants. The classes are defined by upper bounds alone. Consequently an allocation that attempts to estimate an exponent by fitting a power law to the observed frequencies would require justification even if those frequencies could be measured accurately. The procedure below instead uses the frequencies separately at each replication count.

For a design and estimator, jointly denoted by $\mathcal A$, let $R_B(\mathcal A,\cH)$ be the supremum over $H\in\cH$ of the root mean squared error. For an interval $I$ obtained with an admissible design write $W_B(I,\cH)=\sup_{H\in\cH}\E_H|I|$. We say that $I$ is honest over $\cH$ at level $1-\alpha$ if $\inf_{H\in\cH}\Prob_H(\theta\in I)\ge1-\alpha$. All expectations include the randomization of the design. Throughout the paper $\alpha\in(0,1/2)$ is fixed. Constants in $\lesssim$ and $\asymp$ may depend on the fixed class parameters, the threshold and $\alpha$, but not on $B$ or the particular distribution in the class. Define
\begin{equation}\label{eq:rate}
 r_\beta(B)=
 \begin{cases}
 B^{-\beta/(\beta+2)},&0<\beta<2,\\
 B^{-1/2}\log B,&\beta=2,\\
 B^{-1/2},&\beta>2.
 \end{cases}
\end{equation}

\begin{theorem}\label{thm:main}
There is a single design with an estimator $\widehat\theta$ and an interval $I_B$, independent of $\beta,C,u_0$, such that $I_B$ is honest over all distributions on $[0,1]$ for every $B$ and
\[
 R_B(\widehat\theta,\cH_\beta)+W_B(I_B,\cH_\beta)\lesssim r_\beta(B).
\]
For each fixed class, the infimum of $R_B$ over all admissible procedures and the infimum of $W_B$ over all procedures honest on that class are both bounded below by a positive constant times $r_\beta(B)$.
\end{theorem}

Coverage is uniform over mixing distributions, so an investigator can use the interval without knowing whether a margin condition holds. The condition determines how quickly the length decreases. In particular the theorem does not imply uniform consistency over all mixing laws. If a distribution places probability $w$ at $t$, moving just that mass to $t-\delta$ changes the target by $w$. For any fixed $B$, the total variation distance between the two transcript distributions tends to zero with $\delta$, since there are only finitely many possible values of $m\le B$ and at most $B$ requests. A coupling of the counts at each common history bounds this distance by $B$ times the largest distance for a single request. Honesty over both laws then requires expected length at the original law at least $(1-2\alpha)w$ in the limit. This is a limitation on any interval with the stated coverage property.

\begin{theorem}\label{thm:adapt}
Let $\cD_0$ consist of procedures for which the entire list of replication counts is specified independently of the observations, with randomization allowed. For $0<\beta_-<\beta_+<2$,
\begin{equation}\label{eq:adapt}
 \inf_{\mathcal A\in\cD_0}\ \sup_{\beta\in[\beta_-,\beta_+]}
 \frac{R_B(\mathcal A,\cH_\beta)}{r_\beta(B/\log B)}\asymp 1 .
\end{equation}
The same statement holds for expected length when the interval is required to be honest on the union of the classes. If $\beta$ is given, a deterministic list attains $r_\beta(B)$ for both criteria.
\end{theorem}

The supremum in \eqn{eq:adapt} is taken separately at each $B$. Thus the assertion concerns the cost of attaining a collection of rates uniformly, and the exponent giving the largest standardized error can depend on $B$. A fixed allocation with several replication counts is quite adequate when the class is specified. What becomes expensive in the absence of feedback is providing enough groups at every replication count that might be important for some member of the collection. The proof in Appendix~\ref{app:lower} constructs alternatives for which information per trial is concentrated around different replication counts. At $\beta=2$, a different phenomenon occurs. Many counts are needed even for one specified class, and perturbations at all the corresponding distances from $t$ can be incorporated into a single pair of distributions. This is the source of the logarithm in \eqn{eq:rate}.

\subsection{When a group can be sampled further}\label{sec:return}

Consider now an experiment in which each trial can be assigned to a fresh group or to any previously sampled group. The choice may use all preceding outcomes. A new group has an independent latent probability drawn from $H$, and additional trials in an existing group are independent Bernoulli draws with its original probability conditional on the latent variables. In particular, the rule permits an experimenter to observe an initial block and order additional trials only if classification is difficult. The cost of a trial remains one and at most $B$ trials may be taken on any sample path. The comparison allows the upper bound to use the parameters of the specified margin class.

\begin{theorem}\label{thm:return}
In the experiment with continued sampling, for each fixed $\cH_\beta(C,u_0)$ the minimax root mean squared error and the minimax expected length of intervals honest on that class are of order
\begin{equation}\label{eq:return}
 s_\beta(B)=
 \begin{cases}
 B^{-\beta/2},&0<\beta<1,\\
 B^{-1/2}\log B,&\beta=1,\\
 B^{-1/2},&\beta>1.
 \end{cases}
\end{equation}
The upper bound can be attained by sampling a single group at a time and permanently leaving it once the decision to stop that group has been taken.
\end{theorem}

The gain comes from being able to spend a large number of trials on a group that has already proved difficult to classify. In the completed group experiment a large request costs the same whether the first few outcomes would have settled the classification or left it in doubt. This changes the critical exponent from one to two. In particular, for $1<\beta<2$ the parametric rate is available with continued sampling and is unattainable with completed groups. The lower bound in Theorem~\ref{thm:return} allows arbitrary interleaving of groups. Its upper bound controls the effect of exhausting the budget partway through a random sequence of refinements. Appendix~\ref{app:return} gives the proof. The interval in that comparison uses the specified class, whereas the interval of Theorem~\ref{thm:main} covers every mixing distribution.

\subsection{Measurements on a quantum link}\label{sec:quantum}

Consider a two-qubit density matrix $\rho$, a positive semidefinite matrix of trace one on $\mathbb C^2\otimes\mathbb C^2$. For a measurement with positive effects $E_z$ summing to the identity, outcome $z$ has probability $\tr(E_z\rho)$. The target state and its projector are
\[
 |\phi\rangle=(|00\rangle+|11\rangle)/\sqrt{2},\qquad P=|\phi\rangle\langle\phi|.
\]
We use the squared fidelity convention $F(\rho)=\tr(P\rho)$. At the start of a session a state $\rho_i$ is drawn independently from a common law $\Pi$. Conditional on this state, a request for $m_i$ pairs supplies $\rho_i^{\otimes m_i}$. The pairs are separate preparations under the same conditions. If $G$ is the law of $F(\rho_i)$, a device with minimum acceptable fidelity $\tau$ has probability $G(\tau-)$ of an inadequate session. For the motivating example the distribution of interest weights periods of operation equally. Sampling a pair uniformly from all delivered pairs could produce a different distribution if the production rate depends on fidelity.

We consider two classes of measurements. In the unrestricted class the investigator can keep quantum memory between requests and measure any collection of the systems supplied. The sizes of the requests are ordinary classical decisions based on the history available before the new session. In the local class each pair is measured separately with separable effects, which are sums of tensor products of positive operators. Measurement settings may depend on all past classical outcomes, but no quantum memory is retained across pairs. This class includes schemes implemented by separate measurements at the two ends with classical communication on an individual pair. For either class we allow every distribution $\Pi$ inducing a given $G$. This last qualification is material since physical restrictions relating other features of $\rho$ to its fidelity could convey additional information.

The following comparison is used to transfer the statistical results for completed groups to these measurement protocols. It relies on a subfamily in which the state is determined by its fidelity. For any family of possible states the upper bound uses a measurement whose distribution depends on the state only through that same scalar.

\begin{prop}\label{prop:red}
For any class of laws $G$ and loss depending on $G$ and the reported decision, the minimax risk in the unrestricted experiment equals that in \eqn{eq:mixture} with $p=F$. For the local experiment it equals the risk in \eqn{eq:mixture} with $p=(1+2F)/3$. In each case the distribution of $p$ is the image of $G$ under the stated transformation. Both comparisons preserve coverage constraints and restrictions on the replication counts.
\end{prop}

Measuring $\{P,I-P\}$ on each pair gives the unrestricted count. For the local count, draw one of the three Pauli axes $X,Y,Z$ uniformly and independently on each pair. The two sites measure along that axis. Count equal outcomes as a success on $X,Z$ and unequal outcomes as a success on $Y$. The success effect of this verification measurement \citep{zhu} is
\[
 \frac{I}{2}+\frac{X\otimes X-Y\otimes Y+Z\otimes Z}{6}
 =\frac{I+2P}{3}.
\]
The distribution of the count depends on $\rho$ only through $F$. Consequently each class permits the corresponding classical procedure for every admissible law of the states.

For the reverse comparison it suffices to consider the isotropic states
\begin{equation}\label{eq:iso}
 \rho_f=fP+(1-f)(I-P)/3 .
\end{equation}
These states have a common eigenbasis. Simulating their measurement records from a count gives a lower bound that allows arbitrary joint measurements in the unrestricted experiment. The analogous simulation for a single separable measurement uses the bound on the overlap of a product state with the target Bell state. Appendix~\ref{app:red} supplies the details.

For local measurements the threshold on the probability scale is $t=(1+2\tau)/3$. The upper bound on the mass near $\tau$ transforms into \eqn{eq:margin} with a change of constants, because $|p-t|=2|F-\tau|/3$. The unrestricted experiment uses $t=\tau$ and hence provides the lower bound in Theorem~\ref{thm:main} directly, while local measurements achieve its upper bound. The same reasoning applies to Theorem~\ref{thm:adapt}. The two experiments can have different finite sample risks. In particular the proposition does not require a global Bell measurement to have the same per-pair precision as the random local verification measurement. Nor does the local equality describe protocols with a separate quantum memory at each site. Their risks are bounded by the risks for the two classes considered here.

The numerical application in Section~\ref{sec:num} concerns the measurement model and simulated sessions. Two related questions are considered in Appendices~\ref{sec:cal} and~\ref{sec:ppt}. With a bounded calibration error $\varepsilon$ in the pass probability the minimax order becomes $r_\beta(B)+\varepsilon^\beta$. Replacing a fidelity specification by the presence of entanglement leads to a different local measurement and a rate result for two-qubit states. The adjustment in that construction is about $7.03\exp(-m\widehat s_m^2/900)$, where $\widehat s_m$ estimates the smallest eigenvalue after partial transposition. It exceeds one for $m\widehat s_m^2$ below approximately 1,756. The construction is primarily of theoretical interest.

\section{Estimation and inference with unequal replication}\label{sec:method}

\subsection{Estimating a threshold indicator from a binomial count}

For a fixed group size $m$, any statistic $A(K)$ has conditional expectation $\sum_k A(k)b_{mk}(p)$, a continuous function of $p$. Uniform approximation of $\ind\{p<t\}$ by a single such expectation has error at least $1/2$, regardless of $m$. For an interval, however, it suffices to find two statistics with expectations on opposite sides of the indicator and with a small average separation under $H$. Continuity implies that at $p=t$ the expectations must be separated by at least one. Away from $t$ they can be much closer. This observation suggests choosing a statistic that has mean exactly $1/2$ under the boundary value $t$ and then adding and subtracting a function that is appreciable only for counts typical of that boundary value.

Let $J_m$ have the $\Bin(m,t)$ distribution and be independent of $K$. Denote conditional expectation given $p$ by $\E_p$. Define
\begin{align}
 A_m(k)&=\Prob(J_m>k)+\tfrac12\Prob(J_m=k),\nonumber\\
 W_m(k)&=c_m A_m(k)\{1-A_m(k)\},\qquad
 c_m=\frac{1}{2\E_t[A_m(K)\{1-A_m(K)\}]} .
 \label{eq:weights}
\end{align}
All probabilities in these formulas can be tabulated before the experiment. The quantity $A_m(k)$ is the upper binomial tail with half weight at the observed count. Integrating out $J_m$ avoids any additional simulation or physical measurement. The multiplier $c_m$ makes both conditional inequalities below tight in the appropriate one-sided limits at $t$. In particular the expression for $W_m$ depends only on the reference distribution, even if the mixing distribution assigns all its mass very close to $t$.

\begin{lemma}\label{lem:bounds}
For every $m\ge1$ and $p\in[0,1]$, $2\le c_m\le3$, $0\le W_m\le3/4$ and
\begin{align}
 \E_p\{A_m(K)-W_m(K)\}&\le\ind\{p<t\}
        \le\E_p\{A_m(K)+W_m(K)\},\label{eq:bracket}\\
 \E_p|A_m(K)-\ind\{p<t\}|&\le \exp\{-m(p-t)^2\},\qquad
 \E_p W_m(K)\le 3\exp\{-m(p-t)^2\}.\label{eq:tail}
\end{align}
\end{lemma}

\begin{figure}[tbp]
 \centering\includegraphics[width=.97\linewidth]{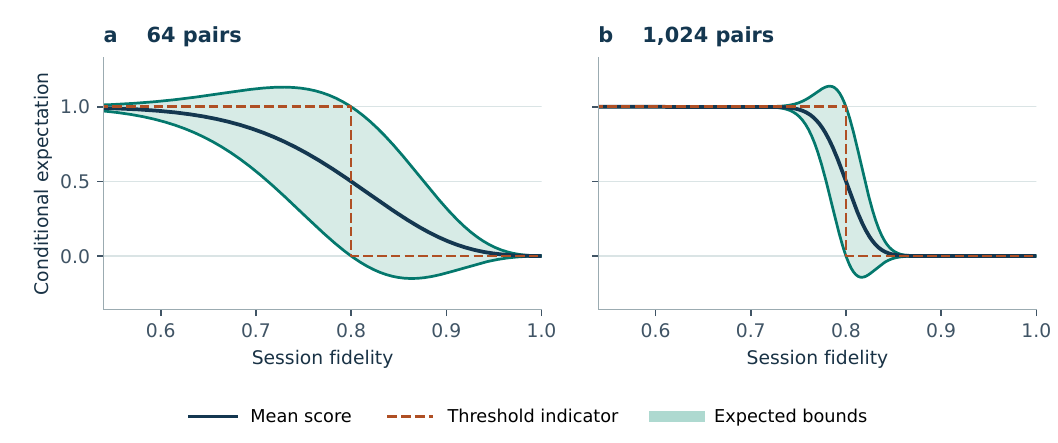}
 \caption{Conditional expectations of $A_m$ and $A_m\pm W_m$ for the local measurement at $\tau=0.80$. The vertical distance between the bounds equals one at the threshold for both replication counts. The region over which it is appreciable becomes smaller as $m$ increases. Individual scores need not be probabilities.}
 \label{fig:bounds}
\end{figure}

Figure~\ref{fig:bounds} shows these expectations on the fidelity scale. The width at $t$ is forced by the discontinuity of the target, but its contribution to an interval for the population probability depends on how much mass $H$ assigns to a neighborhood of radius $m^{-1/2}$. For instance, integrating \eqn{eq:tail} over the intervals $|p-t|\le m^{-1/2}$ and $2^j m^{-1/2}<|p-t|\le 2^{j+1}m^{-1/2}$ gives
\begin{equation}\label{eq:average}
 |\E_H A_m-\theta|\le\E_H W_m\lesssim m^{-\beta/2},\qquad H\in\cH_\beta ,
\end{equation}
where $\E_H$ averages over both the group and its count. The tail beyond $u_0$ is exponentially small. A related margin argument for majority decisions is given by \citet{yiliu}. The two quantities in \eqn{eq:average} can nevertheless differ substantially, because errors of opposite sign may cancel in the first while the second is the expectation of a nonnegative statistic.

Write $a_m(p)=\E_p A_m(K)$, $a_m^0(p)=\Prob_p(K/m<t)$ and let $b_m$ and $b_m^0$ denote their respective biases after averaging over $H$. The distinction between bias and the bound on its magnitude matters even for distributions with bounded densities. If the left and right limits of the density at $t$ are $c_-$ and $c_+$, Proposition~\ref{prop:bias} gives $\sqrt m\,b_m\to(c_+-c_-)\sqrt{t(1-t)/\pi}$. The corresponding limit for $\sqrt m\,\E_H W_m$ depends on the sum of the two limits. Thus the bias can cancel to first order even though the allowance needed without a smoothness assumption remains appreciable. Appendix~\ref{app:bias} gives the expansions and their implications for interval coverage.

\subsection{Allocation among replication counts}\label{sec:allocation}

Suppose first that the largest replication count $m_L$ has been chosen, with $m_j=m_0 2^j$ for $0\le j\le L$. The variance of a sample mean of $A_{m_L}$ based on $\lfloor B/m_L\rfloor$ independent groups is of order $m_L/B$ when the limiting proportion is interior. Much of this variance would be present even if each group were classified perfectly. Reducing the error in the classification of a small fraction of the population by increasing every group size therefore has a cost that may be disproportionate to the improvement in the approximation. The multilevel representation
\begin{equation}\label{eq:tel}
 \E_H A_{m_L}=\E_H A_{m_0}+
 \sum_{j=1}^L\{\E_H A_{m_j}-\E_H A_{m_{j-1}}\}
\end{equation}
permits a different allocation. Only the last difference requires groups of size $m_L$. Moreover, comparing the two counts for the same group eliminates much of the variation between latent probabilities, provided the statistic at each replication count is already a good approximation to the same indicator.

For $m=m_j$, $j>0$, select a uniform half of the trials and write $K'$ for the number of successes in that half. Conditional on the full count $K=k$, $K'$ is hypergeometric with a distribution independent of $p$. Taking conditional expectation of $A_m(K)-A_{m/2}(K')$ given $K$ gives
\begin{equation}\label{eq:correction}
 D_j(k)= A_m(k)-
 \sum_a A_{m/2}(a)
 \frac{\binom{k}{a}\binom{m-k}{m/2-a}}{\binom{m}{m/2}},
 \qquad D_0(k)=A_{m_0}(k).
\end{equation}
This conditioning reduces variance and requires only the total for a group. If $K_{ji}$ are counts from $n_j$ independent new groups of size $m_j$, with independent samples for different $j$, write
\begin{equation}\label{eq:point}
 \widetilde\theta=\sum_{j=0}^L\overline D_j,\qquad
 \overline D_j=\frac{1}{n_j}\sum_{i=1}^{n_j}D_j(K_{ji}),\qquad
 \widehat\theta=\prj(\widetilde\theta),
\end{equation}
where $\prj(x)=\min(1,\max(0,x))$. Conditional on a design selected independently of the estimation sample, $\widetilde\theta$ has bias $b_{m_L}$ and variance $\sum_{j=0}^L V_j/n_j$ with $V_j=\var_H(D_j)$. These formulas are exact. In particular the bias depends only on the largest group size, whereas the entire allocation contributes to the variance.

For positive variances and real sample sizes with $\sum_j m_j n_j=B_e$, the constrained minimum of this variance is
\begin{equation}\label{eq:ideal}
 \frac{1}{B_e}\left(\sum_{j=0}^L\sqrt{m_jV_j}\right)^2,\qquad
 n_j=\frac{B_e\sqrt{V_j/m_j}}{\sum_{i=0}^L\sqrt{m_i V_i}} .
\end{equation}
Equation~\eqn{eq:ideal} is the multilevel allocation of \citet{giles}. Its use here requires choosing a terminal size and allocating observations to corrections with unknown variances. A direct estimate of $V_j$ can be zero when the pilot happens to miss a small fraction of groups near $t$. Giving such a level negligible weight can cause appreciable error in \eqn{eq:point}. Moreover, the final sample must supply information about the bias as well as the variance. We use a probability that controls both quantities and permits a comparison across sizes without assuming that the mixing distribution has a density.

To estimate the allocation we use the following probability at each replication count,
\begin{equation}\label{eq:q}
 q_j=\E_H\exp\{-m_j(K/m_j-t)^2/2\},\qquad K\sim P_{H,m_j}.
\end{equation}
This quantity can be estimated without comparing adjacent samples. For each new pilot group draw an independent $U$ uniformly on $[0,1]$ and record the auxiliary indicator $U\le\exp\{-m_j(K/m_j-t)^2/2\}$. The indicators at the same size are independent Bernoulli variables of mean $q_j$. The choice of the exponential is useful for two reasons. Its mean dominates both the second moment of the correction at that size and the magnitude of the remaining bias, up to absolute constants. Also, a small value at one size implies an upper bound of the same order for all larger sizes in the sequence. This second property permits a stopping rule without a lower bound on the amount of probability near $t$.

Reserve $B_p=\lfloor B/6\rfloor$ trials for the pilot and set $B_e=B-B_p$. Starting at $m_0=16$, take fresh groups of size $m_j$ until the auxiliary indicator has equalled one $r$ times, with $r=6$ in the main study. Write $N_j$ for the number of groups required. Upon completion of that level set $\widehat q_j=r/N_j$ and double the group size. Stop at the first level $L$ where the remaining pilot budget cannot pay for the next group before the $r$th success. If the last affordable group completes the level, advance to the next level before stopping. In either case $L$ is the first uncompleted level. The estimation sample includes groups of size $m_L$ but uses no estimate of $q_L$ from the censored waiting time. Restricting the pilot to a fixed budget makes $L$ random and selects the observed $N_j$'s. The proof in Appendix~\ref{app:upper} uses the joint law of the potential waiting times to account for this selection.

For $L\ge1$ put
\[
 n_*=\lfloor B_e/(4m_L)\rfloor,\qquad
 B_r=B_e-n_*\sum_{j=0}^L m_j,\qquad
 S=\sum_{j<L}\sqrt{m_j\widehat q_j}.
\]
The number of independent estimation groups at each size is
\begin{equation}\label{eq:allocation}
 n_j=n_*+\left\lfloor\frac{B_r}{S}\sqrt{\frac{\widehat q_j}{m_j}}\right\rfloor
 \quad(0\le j<L),\qquad n_L=n_*.
\end{equation}
For $L=0$ take $n_0=\lfloor B_e/m_0\rfloor$ and $S=0$. If $B_e<4m_0$, use $\widehat\theta=1/2$ and $I_B=[0,1]$ without sampling. Completing level $L-1$ requires at least $r m_L/2$ pilot trials, so $n_*\ge1$ for the specified fractions and any fixed integer $r\ge3$. Since $\sum_{j\le L}m_j<2m_L$, the common allocation consumes at most half the estimation budget. The floors in \eqn{eq:allocation} keep total expenditure within the remainder. The common allocation is useful even for levels of small variance, because the largest weight of a single observation enters the length of the interval as well as the variance of the estimate.

The split between the pilot and estimation samples entails a loss of precision. At a fixed terminal size and with fixed allocation proportions, ignoring rounding and treating every trial as interchangeable, restricting estimation to $5B/6$ multiplies the variance by $6/5$ and the standard error by about $1.095$. This calculation isolates the cost of the split. The actual change also depends on the selected sizes and on unused budget. Pooling the pilot and estimation counts at a selected size would generally invalidate the conditional expectation identity in \eqn{eq:point}, since completion of a pilot level selects counts near the threshold. One option for partial reuse would be to reserve a fixed initial sample at $m_0$ for estimating the first mean, with a deterministic weight. If those observations also inform the design, their error must be bounded unconditionally and combined with a conditional bound for the remaining independent sample, for instance by splitting the error probability. We retain the independent split to obtain a single conditional guarantee.

\subsection{A confidence interval conditional on the allocation}\label{sec:ci}

In principle one could construct a separate interval for each of the expectations in \eqn{eq:tel} and combine their endpoints. A simultaneous adjustment across the levels would then enter the width of the resulting interval, even if many of the differences were estimated very precisely. We use a single product over all the groups in the estimation sample. The product uses the same sign for every term in a one-sided bound and accounts for classification error only at the largest replication count. It is related to the product inequalities used for bounded means by \citet{waudby}. The centering constants below can be chosen without estimating the means of the corrections. A convenient choice is $d_0=1/2$ and $d_j=0$ for $j>0$.

Define $W_{j,L}(k)=W_{m_L}(k)$ for $j=L$ and zero otherwise, and write
\[
 Y_j^\pm(k)=D_j(k)\pm W_{j,L}(k),\quad
 Z_{ji}^\pm=\frac{Y_j^\pm(K_{ji})-d_j}{n_j},\quad
 b=\max_{j\le L,\,0\le k\le m_j}
 \frac{|D_j(k)-d_j|+W_{j,L}(k)}{n_j}.
\]
For $x=\log(2/\alpha)$, choose a positive $\lambda$ from the pilot and design alone such that $\lambda b<1$. With $\ell$ and $u$ given by
\begin{align}
 \ell&=\tfrac12+\lambda^{-1}\bigg\{\sum_{j,i}\log(1+\lambda Z_{ji}^-)-x\bigg\},\nonumber\\
 u&=\tfrac12-\lambda^{-1}\bigg\{\sum_{j,i}\log(1-\lambda Z_{ji}^+)-x\bigg\},\label{eq:ci}
\end{align}
take $I_B=[\prj(\ell),\prj(u)]$. The inequality $\log(1+s)\le s$ implies $\ell\le\widetilde\theta\le u$ and hence $\widehat\theta\in I_B$. We use
\begin{equation}\label{eq:lambda}
 \lambda=\min\left\{\frac{0.72}{b},
      \frac{\sqrt{2x}}{0.09S/\sqrt B+5m_L/B}\right\},
\end{equation}
with an infinite first entry for $b=0$. We call \eqn{eq:allocation} and \eqn{eq:lambda} the reference rule. The constants were chosen informally after inspecting interval lengths and coverage in exploratory simulations of the five populations in Section~\ref{sec:num}. There was no prespecified optimization criterion or complete record of the candidate triples. The first constant sets the maximum absolute argument of the logarithmic correction, and the remaining two scale the allocation and terminal size terms in the bound of Appendix~\ref{app:upper}. The rate proof allows any fixed first constant in $(0,1)$ and fixed positive coefficients in the denominator. We examine sensitivity to all three choices and also derive an alternative with an explicit objective.

\begin{prop}\label{prop:ci}
For every mixing law the interval \eqn{eq:ci} has coverage at least $1-\alpha$ conditional on the pilot. This assertion holds for any selection of $L$, positive $n_j$ and admissible $\lambda$ based on data independent of the estimation sample.
\end{prop}

The interval admits a useful decomposition that separates the effect of residual classification error from the sampling uncertainty. Let $\psi(s)=s-\log(1+s)$ for $s>-1$, and let $\overline W_L$ be the average of $W_{m_L}$ over the last level of the estimation sample. Subtraction of the two expressions in \eqn{eq:ci} gives the exact identity
\begin{equation}\label{eq:length}
 u-\ell=2\overline W_L+\frac{2x}{\lambda}
 +\frac{1}{\lambda}\sum_{j,i}
 \{\psi(\lambda Z_{ji}^-)+\psi(-\lambda Z_{ji}^+)\}.
\end{equation}
The first term estimates twice the bound on the absolute bias at $m_L$. The second is deterministic conditional on the pilot and the third is nonnegative and approximately quadratic in the individual centered contributions. Increasing $m_L$ can decrease the first term while increasing the second through the common allocation $n_*$. This tradeoff is obscured by a comparison of empirical coverages alone, particularly when nearly every simulated interval covers. Appendix~\ref{sec:decomp} uses \eqn{eq:length} to measure the three contributions separately, accounting for any reduction in length caused by projection.

\subsection{Choosing the allocation for interval length}\label{sec:width}

The loss in precision from reserving observations for a large terminal group can be substantial when the last correction has a small variance. The identity \eqn{eq:length} suggests accounting directly for the influence of each observation on the logarithmic remainder. Conditional on a fixed pilot, put
\[
 b_j=\max_k\{|D_j(k)-d_j|+W_{j,L}(k)\},\qquad
 a_j=\E_H\{(D_j-d_j)^2+W_{j,L}^2\}.
\]
The inequality $0\le\psi(y)\le y^2/\{2(1-|y|)\}$ for $|y|<1$ follows by integrating the derivative. Adding the contributions of the two signs eliminates the cross term in the numerator and yields
\begin{equation}\label{eq:lenbound}
 \E_H(|I_B|\mid\text{pilot})\le 2\E_H W_{m_L}
 +\frac{2x}{\lambda}+\lambda\sum_{j=0}^L\frac{a_j}{n_j-\lambda b_j}.
\end{equation}
The first term is fixed once the terminal size is chosen. We minimize the last two terms after replacing the unknown $a_j$ by positive working values $s_j^2$. The resulting criterion guides a design. Its numerical value need not bound the length when the working values differ from the true moments.

\begin{prop}\label{prop:width}
Let $R=B_e-\sum_{j\le L}m_j>0$, $A=\sum_j s_j\sqrt{m_j}$, $D=\sum_j m_j b_j$, and $z_x=\sqrt{2x}$. Among real $n_j>\lambda b_j$ with $\sum_j m_j n_j=R$ and $\lambda>0$, the minimum of $2x/\lambda+\lambda\sum_j s_j^2/(n_j-\lambda b_j)$ is attained at
\begin{equation}\label{eq:lenopt}
 f=\frac{R}{A\sqrt R+z_xD},\qquad
 \lambda=z_x f,\qquad
 n_j^\circ=f\{\sqrt R\,s_j/\sqrt{m_j}+z_x b_j\}.
\end{equation}
Taking $n_j=\lceil n_j^\circ\rceil$ preserves the budget and the conditional coverage in Proposition~\ref{prop:ci}. With the working values below the resulting estimator and interval also satisfy the risk and length bounds of Theorem~\ref{thm:main}.
\end{prop}

For fixed $\lambda$, the effective sample sizes $n_j-\lambda b_j$ have cost $R-\lambda D$. Applying the allocation identity \eqn{eq:ideal} gives the minimum criterion $2x/\lambda+\lambda A^2/(R-\lambda D)$. Its derivative vanishes when $z_x/\lambda=A\sqrt R/(R-\lambda D)$ and changes from negative to positive there. Substitution gives \eqn{eq:lenopt}. The reserve $\sum_jm_j$ covers rounding, and the strict inequalities on the effective sizes give $\lambda b<1$. For the pilot in Section~\ref{sec:allocation}, $R$ is bounded below by a positive multiple of $B$ whenever the procedure samples groups. Appendix~\ref{app:upper} establishes the rate assertion.

Our working values use $s_0=b_0$ and, for $L\ge1$,
\begin{equation}\label{eq:scales}
 s_j=d_*\sqrt{\widehat q_j}\quad (0<j<L),\qquad
 s_L=b_L\sqrt{\min(1,r m_L/B_p)},\qquad d_*=\max_k|D_1(k)|.
\end{equation}
The first correction supplies a fixed scale for the intermediate corrections. The last factor is obtained by equating the expected cost $rm_L/q_L$ to the pilot budget and truncating the resulting probability at one. It is a working approximation, particularly when a cap ends the pilot. In contrast to \eqn{eq:allocation}, the additive part of the allocation in \eqn{eq:lenopt} depends on the range of each correction. The two allocations can have different variances, since reducing the upper bound on length may leave fewer groups at levels that contribute most of the sampling variance.

\section{Consequences for experimental design}\label{sec:conseq}

\subsection{The range of replication counts}

The proof of Theorem~\ref{thm:main} yields a bound for an individual mixing law that is helpful in interpreting the stopping rule. For the probabilities in \eqn{eq:q} define
\begin{equation}\label{eq:oracle}
 j_*=\min\{j:q_j\le m_j/B\},\qquad M_*=m_{j_*},\qquad
 \mathcal S_B(H)=\sum_{j<j_*}\sqrt{m_j q_j}+\frac{M_*}{\sqrt B}.
\end{equation}
The expected number of trials required for $r$ auxiliary successes at size $m_j$ is $rm_j/q_j$. Thus $M_*$ is the first size at which a single such experiment costs at least $rB$ in expectation. It serves as a deterministic scale for analysis, although the design never estimates $j_*$ explicitly. Appendix~\ref{app:upper} shows that for each $H$,
\begin{equation}\label{eq:individual}
 \{\E_H(\widehat\theta-\theta)^2\}^{1/2}+\E_H|I_B|
       \lesssim \mathcal S_B(H)/\sqrt B.
\end{equation}
The term for the last size and the sum for the smaller sizes arise from different parts of the proof. Stopping too early can leave a sizeable classification error. Continuing too far can leave too few independent groups to estimate the last correction. The two relevant bounds are $\E_H q_L^2\lesssim (M_*/B)^2$ and $\E_H m_L^2\lesssim M_*^2$. Neither statement requires $q_j$ to follow a particular power law.

For $H\in\cH_\beta$ one has $q_j\lesssim m_j^{-\beta/2}$ and $M_*\lesssim B^{2/(\beta+2)}$. The sum in \eqn{eq:oracle} then gives \eqn{eq:rate}. If instead $|p-t|\ge\delta$ almost surely for some fixed $\delta>0$, the $q_j$ decay exponentially in $m_j$, $M_*$ grows at most logarithmically in $B$, and the sum is bounded. Thus the design also gives the parametric order for a population separated from the threshold without requiring the size of the gap. This case is of some practical relevance when a session is drawn from a finite collection of links, all of which operate at fidelities bounded away from the specification. It is possible for the same collection to present considerable difficulty at moderate budgets if even one of the fidelities lies close to the specification.

A complementary consideration is how much a group of size $m$ reveals about mass at distance $h$ from the threshold. To see why data at different sizes can be necessary, compare the distributions
\begin{equation}\label{eq:perturb}
 U_h=\tfrac23\delta_{t-h}+\tfrac13\delta_{t+2h},
 \qquad V_h=\tfrac23\delta_{t+h}+\tfrac13\delta_{t-2h},
\end{equation}
where $\delta_a$ denotes a point mass at $a$. Both distributions have mean $t$ and second moment $t^2+2h^2$, whereas their probabilities below $t$ differ by $1/3$. Thus neither a single observation nor a pair from the same group can distinguish them. Appendix~\ref{app:lower} bounds the information per trial for a change in the relative weights of these distributions by a multiple of $h^2\min\{(mh^2)^3,(mh^2)^{-1}\}$, apart from the weight and the squared size of the perturbation. The bound is largest in order near $m=h^{-2}$. A much smaller group has little power to distinguish the mixtures because the first two moments coincide. At much larger sizes the cost of a group grows while the information in its mixture label remains bounded. This dependence on group size is used to compare adaptive and prespecified designs.

\subsection{Limits on replication}
A bound $M$ on group size restricts the experiment to the first $M$ moments of the mixing distribution. Even if all these moments were known exactly, the largest possible difference in $\theta$ between two compatible distributions in a fixed margin class has order $M^{-\beta}$ (Theorem~\ref{thm:cap}). A related restriction occurs when all groups must have a common size. Increasing that size reduces the ambiguity but also reduces the number of independent groups. Proposition~\ref{prop:fixed} in Appendix~\ref{app:cap} gives a lower bound for the resulting risk that separates the common size design from the design of Theorem~\ref{thm:main}.

\section{Numerical results}\label{sec:num}

\subsection{Allocation and estimation error}

We used the local measurement in Section~\ref{sec:quantum} with $\tau=0.80$, so that $t=13/15$. We first consider three distributions indexed by $\beta=1,2,3$, for which
\[
 F=0.80+0.15 S_0 U^{1/\beta},\qquad
 \Prob(S_0=-1)=1/4,\quad \Prob(S_0=1)=3/4,
\]
where $U$ is uniform on $[0,1]$ and independent of $S_0$. The fraction of sessions falling below the required fidelity is $1/4$ in all three populations. On the measurement scale, $\Prob(|p-t|\le u)=(10u)^\beta$ for $0\le u\le0.10$. Varying $\beta$ therefore changes the difficulty of classifying sessions while leaving the sampling variance of the unobserved indicator unchanged. The unequal weights on the two sides of $t$ ensure that the leading terms of the two biases in \eqn{eq:constants} are nonzero. We examine the effect of relaxing this feature separately below.

Two discrete distributions illustrate the role of the distance between the threshold and the nearest support point. In the first we use the six fidelities $0.76$, $0.84$, $0.91$, $0.87$, $0.85$ and $0.82$ reported after transmission for links AB, AC, AD, BC, BD and CD in Figure~S9 of \citet{liunetwork}. Assigning probability $1/6$ to each value gives a mean of about $0.842$ and a probability of $1/6$ below the threshold. We take the published point estimates as fixed inputs to a simulation. The support points are estimates for different links. They provide neither a sample of time periods on a single link nor the original counts needed for inference on session quality. All results for this law refer to a synthetic population. In the second discrete distribution the fidelities are $0.68$, $0.80$ and $0.92$ with probabilities $0.20$, $0.25$ and $0.55$. The target is $0.20$ because equality counts as meeting the requirement. This distribution violates \eqn{eq:margin} for every $\beta>0$.

At each $B=2^{16},2^{18},\ldots,2^{26}$ we simulated 2,000 independent experiments for each population using the pilot fraction $1/6$, $m_0=16$, $r=6$ and $\alpha=0.05$. The pilot and interval constants were common to all populations after exploratory calculations. For computational convenience we integrated the binomial probabilities over the mixing distribution, using differences of incomplete beta integrals in the continuous cases. We could then generate each pilot waiting time directly from its negative binomial distribution and the histogram of counts in an estimation sample from the corresponding multinomial distribution. This procedure has the same sampling law as generating the sessions individually. Only the waiting times and the budget enter the allocation. The high budgets permit comparison across a range of replication counts and may exceed the capacity of an operating link.

We compared the reference estimate with a feasible common size rule using $m=\sqrt{B}$ and with three benchmarks supplied with the mixing distribution at the design stage. For a common size $m$ and $n=\lfloor B/m\rfloor$, the mean squared error of the proportion of groups with $K/m<t$ is
\[
 (b_m^0)^2+(\theta+b_m^0)(1-\theta-b_m^0)/n .
\]
For the sample mean of $A_m$ it is $b_m^2+\var_H(A_m)/n$. We minimized each expression over powers of two from $16$ through $\min(B,2^{17})$. For the third comparison we used the unprojected multilevel estimate in \eqn{eq:point} with every feasible terminal size on the same grid. We allocated one group to each included level, applied \eqn{eq:ideal} to the balance with the true $V_j$, rounded the additional numbers of groups down, and minimized $b_{m_L}^2+\sum_j V_j/n_j$ over the candidate terminal sizes. This last comparison assesses the combined cost of the pilot, the choice of terminal size and the common minimum allocation for inference. All three calculations refer to particular estimators and a finite grid. In particular a population can favor a common size outside the grid or an estimator that uses the count histogram differently.

\begin{figure}[tbp]
\centering\includegraphics[width=.99\linewidth]{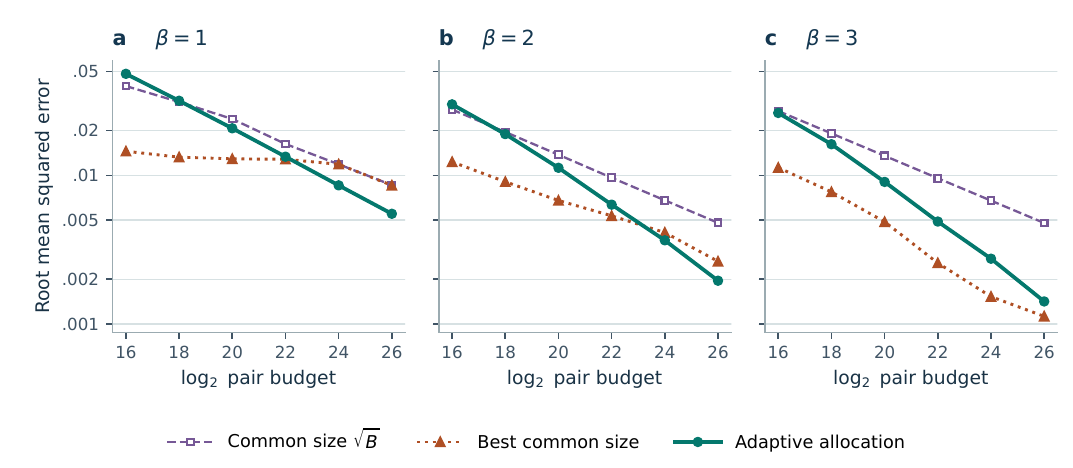}
\caption{Root mean squared error as a function of the number of pairs available in the three continuous populations. The adaptive estimates use 2,000 replications at each budget. Both common size rules classify a group by $K/m<t$. One uses $m=\sqrt B$ and the other minimizes risk on a grid with knowledge of the mixing law. The vertical scale is logarithmic.}\label{fig:risk}
\end{figure}

\begin{table}[tbp]
\centering
\caption{Root mean squared errors and nominal 95\% interval performance. Adaptive denotes the reference rule and $m_L$ its median terminal size. The $\sqrt B$ column uses the feasible common size indicator. Best selects the common size on a grid with knowledge of the law. ML uses the law to allocate a multilevel sample. Only the adaptive rule contributes to the last two columns.}\label{tab:results}
\small
\setlength{\tabcolsep}{4pt}
\begin{tabular}{@{}lrrrrrrrr@{}}
\toprule
& & & \multicolumn{4}{c}{Root mean squared error}&\multicolumn{2}{c}{Interval}\\
\cmidrule(lr){4-7}\cmidrule(l){8-9}
Law & $\log_2 B$ & $m_L$ & Adaptive & $\sqrt{B}$ & Best & ML & Length & Coverage\\
\midrule
$\beta=1$ & 18 & 2,048 & 0.0318 & 0.0312 & 0.0133 & 0.0275 & 0.4886 & 1.0000 \\
 & 22 & 16,384 & 0.0134 & 0.0163 & 0.0128 & 0.0115 & 0.2148 & 1.0000 \\
 & 26 & 65,536 & 0.0055 & 0.0086 & 0.0086 & 0.0048 & 0.0833 & 1.0000 \\
\addlinespace[3pt]
$\beta=2$ & 18 & 2,048 & 0.0190 & 0.0196 & 0.0091 & 0.0128 & 0.2867 & 1.0000 \\
 & 22 & 8,192 & 0.0064 & 0.0096 & 0.0053 & 0.0041 & 0.0766 & 1.0000 \\
 & 26 & 32,768 & 0.0020 & 0.0048 & 0.0026 & 0.0013 & 0.0199 & 1.0000 \\
\addlinespace[3pt]
$\beta=3$ & 18 & 1,024 & 0.0162 & 0.0192 & 0.0077 & 0.0093 & 0.1894 & 1.0000 \\
 & 22 & 4,096 & 0.0049 & 0.0096 & 0.0026 & 0.0027 & 0.0446 & 1.0000 \\
 & 26 & 16,384 & 0.0014 & 0.0048 & 0.0011 & 0.0008 & 0.0104 & 0.9985 \\
\addlinespace[3pt]
Six values & 18 & 2,048 & 0.0311 & 0.0306 & 0.0286 & 0.0243 & 0.4126 & 1.0000 \\
 & 22 & 16,384 & 0.0100 & 0.0098 & 0.0098 & 0.0067 & 0.1342 & 1.0000 \\
 & 26 & 32,768 & 0.0029 & 0.0041 & 0.0030 & 0.0017 & 0.0235 & 1.0000 \\
\addlinespace[3pt]
Atom & 18 & 2,048 & 0.1272 & 0.1221 & 0.0573 & 0.1231 & 0.6380 & 1.0000 \\
 & 22 & 16,384 & 0.1262 & 0.1218 & 0.0572 & 0.1229 & 0.5655 & 0.9980 \\
 & 26 & 262,144 & 0.1255 & 0.1240 & 0.0572 & 0.1229 & 0.5632 & 0.9980 \\

\bottomrule
\end{tabular}
\end{table}

Figure~\ref{fig:risk} and Table~\ref{tab:results} show a reversal in the ranking of the procedures as the budget increases. For $\beta=1$ and $B=2^{18}$, the smallest common size on the grid gives an error of $0.01326$ for the ordinary indicator, compared with $0.03179$ for the adaptive estimate. The bias at $m=16$ happens to be only $0.01281$, rising to $0.04255$ at $m=32$. Integer rounding and the finite extent of the support are important at these small sizes. Keeping $m=16$ then leaves little room for improvement as the number of groups increases. At $B=2^{26}$ the best indicator and the best common size average of $A_m$ have errors of $0.00857$ and $0.00997$, respectively. The adaptive estimate has error $0.00552$ with Monte Carlo standard error $0.00008$, compared with $0.00480$ for the multilevel estimate given the mixing law. For $\beta=3$ the ordinary indicator at $m=128$ still gives a smaller error than the adaptive estimate at the largest budget, $0.00113$ compared with $0.00142$. In this case relatively few groups are difficult to classify, and reserving groups at the larger sizes for inference is expensive relative to the accuracy already achieved at a common size.

The feasible common size rule puts the comparison with the best indicator in perspective. At $\beta=3$ the best indicator has a smaller root mean squared error than the reference estimate at each of the six budgets. With $m=\sqrt B$, the ordering is reversed at each budget. At $B=2^{26}$ the three errors are $0.00113$ for the best indicator, $0.00142$ for the reference estimator and $0.00478$ for the feasible indicator. The advantage of choosing the common size with knowledge of the mixing law can be substantial. At $\beta=1$ and $B=2^{18}$ the feasible indicator and the reference estimator are close, and at smaller budgets an implementable common size can perform better. The minimax comparison in Proposition~\ref{prop:fixed} concerns worst case risk and need not predict this ranking for a given law.

The nominal 95\% intervals covered in proportions ranging from $0.998$ to $1.000$ over the 30 settings. The cost of this conservatism is particularly apparent in the population with six possible fidelities. At $2^{18}$ pairs the mean length was $0.413$ for a target of $1/6$. Increasing the budget to $2^{26}$ pairs reduced the mean length to $0.0235$. The population with a mass at the threshold behaves quite differently. Since $a_m(t)=1/2$, that mass contributes exactly $0.125$ to the bias of the unprojected estimate at every terminal size. The root mean squared error of $0.1255$ at the largest budget is consistent with this calculation. The interval remains wide, with a mean length of $0.563$. For this law the continuity argument following Theorem~\ref{thm:main} gives a lower bound of $0.225$ on expected length for any interval honest over all laws. Thus there is room to improve the interval, although increasing the budget alone cannot make an honest interval arbitrarily short.

\subsection{Length and coverage under alternative allocations}\label{sec:paired}

The high coverage in Table~\ref{tab:results} raises two separate questions. How much of the length can be removed by changing the allocation within the finite sample construction, and how much shorter would an interval based on a normal approximation be? To address the first question, we repeated the 30 experiments with a new set of random seeds. Each replicate uses one pilot and two conditionally independent estimation samples, one under \eqn{eq:allocation} and \eqn{eq:lambda}, and the other under \eqn{eq:lenopt}. We refer to these choices as the reference and length allocations, respectively. The comparisons are paired by pilot. In particular, the two estimates have the same conditional bias before projection, so differences in their root mean squared errors primarily reflect the allocation of the estimation samples. This experiment is independent of the one in Table~\ref{tab:results}.

On each estimation sample we also computed the interval
\begin{equation}\label{eq:normal}
 \prj\left[\widetilde\theta-\overline W_L-z\widehat\sigma_D,\
           \widetilde\theta+\overline W_L+z\widehat\sigma_D\right],
 \qquad
 \widehat\sigma_D^2=\sum_{j=0}^L\frac{\widehat V_j}{n_j},
\end{equation}
where projection acts on each endpoint, $\widehat V_j$ is the sample variance of the corrections with divisor $n_j-1$, and $z=\Phi^{-1}(0.975)$. This approximation retains the estimated allowance for classification error, but treats it as fixed when estimating the standard error. Its use would require particular care when the bound on the bias is nearly attained. For instance, for a lower endpoint the mean being estimated before subtracting the normal quantile is $\E_H A_{m_L}-\E_H W_{m_L}$. The variance of its estimator includes the variance of $W_{m_L}$ and its covariance with $D_L$. Neither is included in $\widehat\sigma_D^2$. Sparse observations near the threshold can also give unreliable estimates of the variance of a correction. We use \eqn{eq:normal} as a numerical comparison and make no uniform coverage assertion for it.

We also considered two populations that had not been used in choosing the constants in \eqn{eq:lambda}. In the first, fidelity is uniform on $[0.62,0.98]$. In the second it takes values $0.795,0.805,0.95$ with probabilities $0.35,0.40,0.25$. The latter places three quarters of the population within $0.005$ of the threshold, with no mass exactly at it. The two laws contrast cancellation of classification errors under a smooth density with the difficulty of distinguishing nearly coincident support points. The nominal level was 95\% throughout.

\begin{table}[tbp]
\centering
\caption{Comparison using a common pilot and 2,000 replicates per row. R denotes the reference allocation and L the allocation from \eqn{eq:lenopt}. Length and coverage under R and L use \eqn{eq:ci}. The last two columns use the normal approximation \eqn{eq:normal} on the reference sample. Near denotes the population concentrated on either side of the threshold.}\label{tab:intervals}
\footnotesize\setlength{\tabcolsep}{3.2pt}
\begin{tabular}{@{}lrrrrrrrrr@{}}
\toprule
& &\multicolumn{2}{c}{RMSE}&\multicolumn{2}{c}{Length}&\multicolumn{2}{c}{Coverage}&\multicolumn{2}{c}{Normal}\\
\cmidrule(lr){3-4}\cmidrule(lr){5-6}\cmidrule(lr){7-8}\cmidrule(l){9-10}
Law&$\log_2 B$&R&L&R&L&R&L&Length&Coverage\\
\midrule
$\beta=1$ & 18 & 0.0311 & 0.0348 & 0.4862 & 0.4148 & 1.0000 & 1.0000 & 0.2199 & 0.9870 \\
 & 22 & 0.0138 & 0.0162 & 0.2144 & 0.1803 & 1.0000 & 1.0000 & 0.0908 & 0.9820 \\
 & 26 & 0.0057 & 0.0063 & 0.0832 & 0.0721 & 1.0000 & 1.0000 & 0.0375 & 0.9870 \\
$\beta=2$ & 22 & 0.0064 & 0.0069 & 0.0766 & 0.0699 & 1.0000 & 1.0000 & 0.0319 & 0.9795 \\
$\beta=3$ & 22 & 0.0052 & 0.0046 & 0.0449 & 0.0439 & 1.0000 & 1.0000 & 0.0214 & 0.9605 \\
Six values & 22 & 0.0101 & 0.0123 & 0.1345 & 0.1212 & 1.0000 & 1.0000 & 0.0405 & 0.9450 \\
Atom & 22 & 0.1263 & 0.1262 & 0.5665 & 0.4576 & 0.9985 & 0.9995 & 0.3061 & 0.7370 \\
Uniform & 22 & 0.0103 & 0.0125 & 0.1910 & 0.1604 & 1.0000 & 1.0000 & 0.0844 & 0.9940 \\
Near & 22 & 0.0378 & 0.0529 & 0.7358 & 0.6322 & 1.0000 & 1.0000 & 0.3115 & 0.9980 \\

\bottomrule
\end{tabular}
\end{table}

For $\beta=1$ and $B=2^{22}$, the mean lengths in Table~\ref{tab:intervals} differ by $0.03417$ with paired Monte Carlo standard error $0.00110$, a reduction of about 16\%. The corresponding root mean squared errors increased from $0.01379$ to $0.01618$. Over the 30 settings in Table~\ref{tab:results} the length allocation gave a shorter mean interval in 27. The exceptions were the $\beta=3$ population at $2^{24}$ and $2^{26}$ and the six point population at $2^{26}$. Even for the length allocation the empirical coverage ranged from $0.9995$ to $1$. The optimization reduces the cost of the finite sample construction but leaves considerable conservatism. Results for all budgets, including the normal approximation under both allocations, are in Table~\ref{tab:all}.

At $\beta=1$ and $B=2^{22}$ the normal interval on the reference sample had mean length $0.0908$ and coverage $0.9820$ with Monte Carlo standard error $0.0030$ for coverage. In the population with an atom at the threshold, coverage at the same budget fell to $0.7370$. At the atom the conditional bias of the smoothed indicator and the mean of $W_m$ both equal $1/2$ for every $m$. Thus its contribution to the bias is precisely the amount used to shift the center of the lower endpoint. The randomness of this shift can then affect coverage even if the point estimator is well approximated by a normal variable around its expectation. The comparison illustrates the risk of relying on \eqn{eq:normal} when the mixing distribution is unknown.

\subsection{Smaller experiments, limits on replication and pilot choices}\label{sec:small}

The event counts in Figure~3 of \citet{vanleent} motivate a comparison at budgets of $2^{10}$ to $2^{16}$ pairs with group sizes capped at 32 or 128 and without a cap. At $\beta=1$ and $B=4096$ the uncapped reference estimate had root mean squared error $0.1075$ compared with $0.0833$ for the common size of 64. Mean lengths were $0.9888$ and $0.9561$ for the two finite sample procedures. At this scale neither gave much information about the latent fraction. Tables~\ref{tab:small}--\ref{tab:coeffs} give the results for the smaller experiments and the sensitivity to the pilot and interval parameters. The caps represent hypothetical limits on stability.

\FloatBarrier
\section{Discussion}\label{sec:discussion}

An experimenter who reports only the number of groups classified below a threshold loses information about how close those groups were to meeting the requirement. In the comparison in Appendix~\ref{sec:equal}, a calculation of sampling error based on these classifications gives nearly nominal coverage for one population and misses the target in about a third of experiments for another. Both populations have the same number of difficult cases in expectation at every specified distance from the threshold. What changes is the direction in which their classification errors occur. A design that uses evidence of proximity alone can protect against both possibilities. Such protection has a cost when errors cancel, especially if the investigator is willing to assume smoothness of the mixing density. An interesting question is how much of the gain suggested by \eqn{eq:second} can be obtained under a quantitative smoothness restriction while retaining coverage uniformly over the resulting class.

The interpretation of the unit of replication deserves particular care in quantum experiments. Conditional independence is plausible if a source can be stabilized for a prescribed block and the blocks are sampled independently from the population of interest. If the state drifts during a long block, the product state model may fail precisely at the replication counts that give the greatest resolution near the threshold. One possible response is a physical upper bound on the block size, in which case Theorem~\ref{thm:cap} describes the ambiguity that would remain even with unlimited numbers of blocks. Another is to record the time order and model the drift. That alternative requires specifying whether the target concerns an instantaneous state, a block average or a randomly chosen delivery. Similarly, a performance claim for an entire network would need to account for lost transmissions and the sampling probabilities of the links. The present experiment is conditional on delivered systems and a specified distribution of sessions.

The two sampling rules also pose different questions for further work. The construction in Theorem~\ref{thm:return} uses class information when distributing effort and calibrating uncertainty. Whether continued sampling admits adaptation with the same coverage and expected length properties as Theorem~\ref{thm:main} remains open here. A separate question is the risk as a joint function of the total budget $B$ and a stability limit $M$. The identification bound for known count probabilities does not describe the sampling variability of the polynomial coefficients required at a large but finite $M$. Both questions are relevant to experiments where the cost of changing a source setting is comparable to the cost of the measurements themselves.

\medskip\noindent\textit{Reproducibility.}
Appendices G through L report the full interval comparisons, capped designs, tuning analyses and two extensions of the measurement model. The accompanying source archive contains programs, seeds, numerical inputs and replication records for 60,000 primary experiments, 20,000 experiments on the bias decomposition and 102,000 additional paired comparisons. The implementation evaluates the conditional hypergeometric average on a central range as documented in the archive. The coverage guarantees concern the exact formulas. No session records from a physical device were analyzed.

\FloatBarrier
\begingroup
\pdfbookmark[1]{References}{references}
\bibliographystyle{plainnat}
\bibliography{references}

\endgroup
\clearpage
\appendix
\setstretch{\manuscriptspacing}\normalsize
\begin{center}
\Large\bfseries Appendix\\[4pt]
\large Proofs, additional numerical results and quantum measurements
\end{center}

\section{Local expansions for binomial comparisons}\label{app:bias}

\subsection{Local behavior of the bias}\label{sec:bias}

Let $a_m(p)=\E_p A_m(K)$ and $a_m^0(p)=\Prob_p(K/m<t)$. Denote the biases of their averages by $b_m=\int a_m\dd H-\theta$ and $b_m^0=\int a_m^0\dd H-\theta$. To distinguish the effects of the two sides of the threshold, suppose for this subsection that $H$ has no atom at $t$ and that, as $u\downarrow0$,
\begin{align}
 \Prob_H(t-u\le p<t)&=c_-u^\beta+o(u^\beta),\nonumber\\
 \Prob_H(t<p\le t+u)&=c_+u^\beta+o(u^\beta),
 \label{eq:sides}
\end{align}
where $c_-,c_+\ge0$. Neither the estimator nor the coverage result requires these limits. They specify the distributions for which the constant in the approximation can be computed. Let $v=t(1-t)$, let $\Phi$ be the standard normal distribution function, and set $\mu_\beta=\E[(\max(Z,0))^\beta]$ for $Z$ standard normal.

\begin{prop}\label{prop:bias}
Under \eqn{eq:sides},
\begin{align}
 m^{\beta/2} b_m^0&\longrightarrow (c_+-c_-)\,v^{\beta/2}\mu_\beta,\nonumber\\
 m^{\beta/2} b_m&\longrightarrow (c_+-c_-)\,(2v)^{\beta/2}\mu_\beta,\label{eq:constants}\\
 m^{\beta/2}\E_H W_m&\longrightarrow (c_++c_-)\,\kappa_\beta(v),\nonumber
\end{align}
where
\[
 \kappa_\beta(v)=3\beta\int_0^\infty u^{\beta-1}
 \E\{\Phi(Z+u/\sqrt v)\Phi(-Z-u/\sqrt v)\}\dd u .
\]
In particular $\kappa_1(v)=3\sqrt{v}/(2\sqrt\pi)$. If $H$ has a density $h$ in a neighborhood of $t$ and $h$ is differentiable at $t$, then
\begin{align}
 b_m^0&=\frac{h(t)\{\lceil mt\rceil-mt-t\}+v h'(t)/2}{m}+o(m^{-1}),\nonumber\\
 b_m&=\frac{h(t)(1/2-t)+v h'(t)}{m}+o(m^{-1}).\label{eq:second}
\end{align}
\end{prop}

The difference between the first two limits has a simple origin. At $p=t+u/\sqrt m$ the ordinary indicator compares a count with a fixed number, while $A_m$ averages the comparison with an independent count at $t$. The independent reference count doubles the limiting variance in the normal approximation. Thus smoothing can increase the leading bias when the two sides of the distribution are unequal. Its role here is to obtain explicit inequalities for inference and remove the dependence on the fractional part of $mt$ in \eqn{eq:second}. In particular, even for a density that is constant near $t$, rounding the cutoff to an integer can make the ordinary indicator unusually accurate at one value of $m$ and less accurate at the next. The smooth case is closely related to the small noise expansions of \citet{jochmans}. The term $\lceil mt\rceil-mt$ in this problem comes from the discreteness of the count and the strict inequality in the target. The derivation appears below, including the exact integral that generates this term.

The bias affects inference when investigators treat the group labels $\ind\{K_i/m<t\}$ as observations of the latent indicators and report a binomial confidence interval. With $n$ independent groups these labels are Bernoulli variables with common mean $\theta+b_m^0$. For $0<\theta<1$, let $n,m\to\infty$ so that $\sqrt n b_m^0/\sqrt{\theta(1-\theta)}\to d$. The coverage at $\theta$ of the ordinary score interval for the labels converges to
\begin{equation}\label{eq:wilson}
 \Phi(z-d)-\Phi(-z-d),\qquad z=\Phi^{-1}(1-\alpha/2),
\end{equation}
by applying the binomial central limit theorem to the score test at $\theta$. If the absolute standardized bias diverges, coverage converges to zero. For $m=n$ and $\beta=1$ the limiting shift is $(c_+-c_-)\sqrt{v/\{2\pi\theta(1-\theta)\}}$. In particular, keeping $\theta$ and $c_++c_-$ fixed does not determine the limiting coverage. The same total mass can correspond to nominal coverage or to a substantial deficit.

\subsection{The effect of unequal densities on the two sides of the threshold}\label{sec:equal}

To isolate cancellation in the bias we compared the population with $\beta=1$ in Table~\ref{tab:results} with a second population chosen to have the same distribution of $|p-t|$ and the same value of $\theta$. The first has density $2.5$ on $[t-0.10,t)$ and $7.5$ on $[t,t+0.10]$. The second has density $5$ on $[t-0.05,t+0.05)$ and $10$ on $[t+0.05,t+0.10]$, with zero density elsewhere. In both cases $|p-t|$ is uniform on $[0,0.10]$. In the first population the probability of being to the left, conditional on distance, is $1/4$ at every distance. In the second it is $1/2$ for distances less than $0.05$ and zero for larger distances. The two populations therefore have the same first order constant for $\E_H W_m$ in Proposition~\ref{prop:bias}. The corresponding constants for $b_m$ are $5\sqrt{v/\pi}$ and zero.

\begin{figure}[tbp]
\centering\includegraphics[width=.99\linewidth]{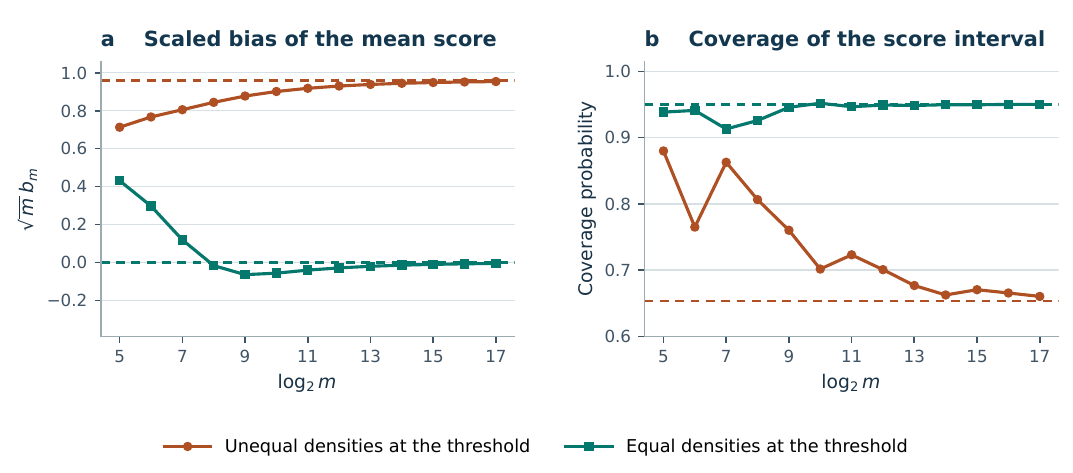}
\caption{Two mixing distributions with the same $\theta$ and the same distribution of $|p-t|$. Panel (a) shows the signed bias of the average of $A_m$ multiplied by $\sqrt m$. Panel (b) gives coverage for $\theta$ of the ordinary 95\% score interval based on $\ind\{K/m<t\}$ with $m$ groups of size $m$. Points are calculated from binomial probabilities. Dashed lines give the corresponding limits in \eqn{eq:constants} and \eqn{eq:wilson}.}\label{fig:bias}
\end{figure}

For a common size $m$ with $n=m$ groups we calculated the probability that the ordinary Wilson interval based on the labels contains $\theta$. If $N$ is the number of groups labelled below the threshold, this probability is obtained by summing the $\Bin(n,\theta+b_m^0)$ probabilities over the integers satisfying $|N-n\theta|\le z\sqrt{n\theta(1-\theta)}$. Figure~\ref{fig:bias} compares the resulting coverages with \eqn{eq:wilson}. For unequal densities the limiting standardized bias is $1.566$, giving limiting coverage $0.653$. When the densities agree at $t$ the limit is $0.95$. At $m=8192$ the two coverages are $0.6768$ and $0.9485$, even though the two populations have essentially the same expected adjustment $2\E_H W_m$ at this size, $0.0632$ and $0.0636$. These are probabilities calculated from the mixture distributions. The oscillation visible at small $m$ is consistent with the integer cutoff in the classification rule. The two distinct limits persist after this rounding effect vanishes.

To compare signed bias with interval length after data dependent allocation, we ran a further 20,000 experiments under these two laws. At $B=2^{22}$ with $r=6$, biases of the reference estimates were $0.00800$ and $-0.00013$ while mean lengths were $0.2126$ and $0.2151$. In the first population, the term $2x/\lambda$ in \eqn{eq:length} accounted for about 64\% of mean length before projection. Appendix~\ref{sec:decomp} gives the decomposition for each choice of $r$. This calculation motivates examining the allocation and the choice of $\lambda$ together.

\FloatBarrier\subsection{Derivation of the expansions}

\begin{proof}[Proof of Proposition~\ref{prop:bias}]
Write $p_m=t+u/\sqrt m$. For $u$ in a fixed bounded set the binomial central limit approximation, uniformly on compact subintervals of $(0,1)$, gives
\[
 a_m^0(p_m)\longrightarrow\Phi(-u/\sqrt v),\qquad
 a_m(p_m)\longrightarrow\Phi(-u/\sqrt{2v}).
\]
For the second limit, write $J_m-K$ as a sum of independent differences of Bernoulli variables. Its mean is $-u\sqrt m$ and its variance divided by $m$ converges uniformly to $2v$. Both approximations hold uniformly in bounded $u$ by the Berry--Esseen inequality, since the variables are bounded and their variances are bounded below. A possible tie contributes $O(m^{-1/2})$, as is seen by bounding the largest atom of a binomial distribution with interior probability. Also
\[
 \sup_k\left|A_m(k)-\Phi\left(\frac{mt-k}{\sqrt{mv}}\right)\right|\longrightarrow0.
\]
Under $p=t$, $A_m(K)$ consequently converges in distribution to a uniform variable on $[0,1]$, and boundedness implies $c_m\to3$. Under $p=p_m$ the conditional expectation of $W_m$ converges to
\[
 w(u)=3\E\{\Phi(Z+u/\sqrt v)\Phi(-Z-u/\sqrt v)\}.
\]
This function is even. Convergence is uniform over bounded $u$, for example by applying the preceding normal approximation along every convergent sequence of values of $u$.

To integrate these limits without assuming a density, define two measures on the positive half line by
\[
 \nu_m^\pm((0,u])=m^{\beta/2}\Prob_H(0<\pm(p-t)\le u/\sqrt m).
\]
By \eqn{eq:sides}, their restrictions to $(0,A]$ converge weakly as finite measures on $[0,A]$ to measures with respective densities $c_\pm\beta u^{\beta-1}$ for every fixed $A>0$. In treating the bias, subtract the value of the indicator separately on each side, using the corresponding one-sided extension of the limiting integrand at zero. There is no atom at zero. For either bias the resulting absolute integrand is bounded by $\exp(-u^2)$ by \eqn{eq:tail} or the binomial deviation bound, and the bound for $W_m$ is $3\exp(-u^2)$. The mass of $(0,u]$ under $\nu_m^\pm$ is at most a constant times $u^\beta$, extending the local bound to larger distances by increasing its constant. The integrals over $u>A$ are therefore uniformly negligible as $A\to\infty$, by summing over $(2^j A,2^{j+1}A]$.

For the ordinary and smoothed comparisons the signed errors on the positive side have limits $\Phi(-u/\sigma)$ with $\sigma=\sqrt v$ and $\sqrt{2v}$, respectively. On the negative side the errors have the opposite sign. Interchanging two nonnegative integrals yields
\[
 \int_0^\infty \beta u^{\beta-1}\Phi(-u/\sigma)\dd u
 =\sigma^\beta\E\{(\max(Z,0))^\beta\}.
\]
The signs give the difference of the constants in the first two assertions of \eqn{eq:constants}, and evenness of $w$ gives their sum in the third. For $\beta=1$, extend the integral of $w$ to the whole line and divide by two. Translation removes $Z$ after the substitution $y=Z+u/\sqrt v$. With independent standard normal $Z_1,Z_2$,
\[
 \int_{\R}\Phi(y)\Phi(-y)\dd y
 =\E\{\max(Z_2-Z_1,0)\}=1/\sqrt\pi.
\]
It follows that $\kappa_1(v)=3\sqrt v/(2\sqrt\pi)$.

For the second order expansions let $g_m$ denote either conditional comparison probability less $\ind\{p<t\}$. Integrating $b_{mk}$ over the unit interval gives $1/(m+1)$ for every $k$. The number of integers $k$ in $[0,m]$ with $k<mt$ is $\lceil mt\rceil$, whereas $\sum_{k=0}^m A_m(k)=\E J_m+1/2=mt+1/2$. Hence the two integrals of $g_m$ with respect to Lebesgue measure are exactly
\[
 \frac{\lceil mt\rceil-mt-t}{m+1},\qquad
 \frac{1/2-t}{m+1}.
\]
For the first moment of the discrepancy, the substitution $p=t+u/\sqrt m$ and the same exponential bound give
\[
 m\int_0^1(p-t)g_m(p)\dd p
 \ \longrightarrow\ 2\int_0^\infty u\Phi(-u/\sigma)\dd u=\sigma^2/2.
\]
The part outside any fixed neighborhood of $t$ is exponentially small for both $H$ and Lebesgue measure. Inside that neighborhood, expand $h(p)=h(t)+(p-t)h'(t)+o(|p-t|)$. Since $m\int |p-t||g_m(p)|\dd p$ is bounded, integration of the remainder gives $o(m^{-1})$ by shrinking the neighborhood. Combining the two integrals proves \eqn{eq:second}.
\end{proof}

\section{Risk and expected length under the estimated allocation}\label{app:upper}
\subsection*{Bounds for the scores and the interval}

\begin{proof}[Proof of Lemma~\ref{lem:bounds}]
Under $p=t$ the counts $J_m$ and $K$ are exchangeable, giving $\E_t A_m=1/2$. If the half weight in $A_m(K)$ is replaced by an independent uniform random variable on $[0,1]$, the result is uniform since each atom fills its own probability interval. Conditioning on $K$ then gives $\var_t(A_m)\le1/12$, so $1/6\le\E_t[A_m(1-A_m)]\le1/4$. The statistic $A_m-W_m=A_m\{1-c_m(1-A_m)\}$ changes sign at most once, from positive to negative with increasing $k$, and has expectation zero at $t$. The increasing likelihood ratio of the binomial family makes its expectation nonpositive for $p\ge t$. Similarly $A_m+W_m-1=(1-A_m)(c_mA_m-1)$ has expectation zero at $t$ and nonnegative expectation for $p<t$. The other sides of the inequalities follow from $A_m\in[0,1]$ and $W_m\ge0$. The endpoint cases follow by limits. For \eqn{eq:tail}, a reversal of the order of the two counts, including a tie, requires a deviation of at least $m|p-t|$ in a sum of $2m$ independent variables of range one. Hoeffding's inequality gives the first bound and $W_m\le3\min(A_m,1-A_m)$ gives the second.
\end{proof}

\begin{proof}[Proof of Proposition~\ref{prop:ci}]
Given the pilot, the expectations of the lower scores in \eqn{eq:ci} satisfy $\sum_{j,i}\E Z_{ji}^-\le\theta-1/2$ by \eqn{eq:tel} and Lemma~\ref{lem:bounds}. Independence of the estimation groups and $1+s\le e^s$ imply
\[
 \E\prod_{j,i}(1+\lambda Z_{ji}^-)
 =\prod_{j,i}(1+\lambda\E Z_{ji}^-)
 \le\exp\{\lambda(\theta-1/2)\}.
\]
All factors are positive. The event $\ell>\theta$ requires the product to exceed the last expression multiplied by $e^x$, and thus has probability at most $e^{-x}$. Using $1-\lambda Z_{ji}^+$ gives $\Prob(u<\theta)\le e^{-x}$ by the same argument. Projection onto $[0,1]$ preserves coverage.
\end{proof}

\subsection{Bounds for the probability used in the pilot}

We give the proof of \eqn{eq:individual} without a margin restriction and then specialize to the classes in Theorems~\ref{thm:main} and \ref{thm:adapt}. Dependence of a constant on $m_0$, the fixed integer $r\ge3$, the pilot fraction and $\alpha$ will be suppressed. We work with $B$ large enough that the pilot and estimation budgets are both bounded below by fixed multiples of $B$ and the fallback rule for small budgets is unnecessary. The bounds extend to the remaining finite set of budgets by enlarging the constants.

\begin{lemma}\label{lem:loc}
The probabilities in \eqn{eq:q} satisfy $q_j\lesssim q_i$ whenever $i\le j$. For any fixed $L$ and $0\le j\le L$,
\begin{equation}\label{eq:loc}
 \E_H(Y_j^\pm-d_j)^2+\E_H(D_j-d_j)^2\lesssim q_j,\qquad
 |b_{m_L}|+\E_H W_{m_L}\lesssim q_L.
\end{equation}
Under \eqn{eq:margin}, $q_j\lesssim m_j^{-\beta/2}$.
\end{lemma}

\begin{proof}
Let $\Delta=p-t$ and $\xi=K/m-p$. The bounds
\begin{equation}\label{eq:kernel}
 e^{-1/8}e^{-m\Delta^2/2}
 \le \E_p e^{-m(\Delta+\xi)^2/2}
 \le C_1e^{-m\Delta^2/4}
\end{equation}
follow from two different uses of the binomial variance and tail. For the lower bound, apply Jensen's inequality to the exponential and use $m\E_p\xi^2=p(1-p)\le1/4$. For the upper bound, use $(\Delta+\xi)^2\ge\Delta^2/2-\xi^2$ and integrate $\Prob_p(m\xi^2>y)\le2e^{-2y}$ to bound $\E_p e^{m\xi^2/2}$ by an absolute constant. For $j>i$, $m_j\ge2m_i$, so the upper bound for $m_j$ is at most a constant times the lower bound for $m_i$ at every $p$. Integrating proves the comparison of the $q_j$'s. The upper bound integrated on successive doubling intervals about $t$, as in \eqn{eq:average}, gives the last assertion.

For $j>0$ apply conditional Jensen's inequality to the difference in \eqn{eq:correction} before averaging over the count. The mean absolute difference is bounded by the sum of the two mean absolute errors in \eqn{eq:tail} at sizes $m_j$ and $m_j/2$. This gives $\E_H|D_j|\le2\E_H e^{-m_j\Delta^2/2}\lesssim q_j$. The second moment satisfies the same bound since $|D_j|\le1$. The bound on the adjustment and its second moment follows from \eqn{eq:tail} and $W_m\le3/4$, and the bias is bounded by its mean by \eqn{eq:bracket}. At $j=0$ all variables are bounded and $q_0\ge e^{-m_0/2}$. These inequalities prove \eqn{eq:loc}.
\end{proof}

\subsection{Stopping the pilot}

\begin{lemma}\label{lem:pilot}
Let $\|X\|_a=(\E_H|X|^a)^{1/a}$, and define $T=\sum_{j<L}\sqrt{m_j}q_j/\sqrt{\widehat q_j}$, interpreting empty sums as zero. With the notation in \eqn{eq:oracle},
\begin{equation}\label{eq:pilot}
 \|m_L\|_2\lesssim M_*,\qquad \|q_L\|_2\lesssim M_*/B,\qquad
 \|S\|_2+\|T\|_2\lesssim\mathcal S_B(H).
\end{equation}
\end{lemma}

\begin{proof}
Construct independent potential waiting times $N_j$ at every level, including those that will never be reached. Each is the sum of $r$ independent geometric variables with probability $q_j$, counting the successes among the trials. The pilot stops at $L=\min\{j:\sum_{i\le j}m_iN_i>B_p\}$. This construction allows us to take moments before selecting which waiting times are observed. For each fixed $a\ge1$, the geometric tail bound gives $\|N_j\|_a\lesssim_a 1/q_j$. Observing at least $r$ successes among $n$ auxiliary indicators requires a subset of $r$ successes, so $\Prob(N_j\le n)\le (n q_j)^r/r!$. In particular, for $j\ge j_*$,
\begin{equation}\label{eq:reach}
 \Prob(L>j)\le \min\{1,(B_p q_j/m_j)^r/r!\}
 \lesssim 2^{-r(j-j_*)}.
\end{equation}
Here $q_j\lesssim q_{j_*}\le M_*/B$ by Lemma~\ref{lem:loc}. Summation of $m_{j+1}^2\Prob(L>j)$ for $j\ge j_*$ gives a bound of order $M_*^2$, since $r>2$. The remaining values of $m_L$ are at most $M_*$.

For the second assertion of \eqn{eq:pilot} we must also control the probability of stopping before $j_*$. For $j<j_*$ Markov's and Minkowski's inequalities imply
\[
 q_j^2\Prob(L=j)\le\frac{q_j^2}{B_p^2}
       \left\|\sum_{i\le j}m_i N_i\right\|_2^2
 \lesssim B^{-2}\left(\sum_{i\le j}m_i q_j/q_i\right)^2
 \lesssim (m_j/B)^2 .
\]
Summing these bounds gives $O((M_*/B)^2)$. On the event $L\ge j_*$, the bound $q_L\lesssim M_*/B$ holds pointwise. This accounts for both possibilities without assigning an untruncated negative binomial law to a waiting time that has been observed to finish.

Finally, define $\widehat q_j=r/N_j$ also for the potential waiting times. The subset bound above gives $\Prob\{(q_jN_j)^{-1}>y\}\le\min(1,y^{-r}/r!)$. Thus $(\widehat q_j/q_j)^{1/2}$ and $(q_j/\widehat q_j)^{1/2}$ have bounded fourth moments, the latter by the ordinary moment bound. By H\"older's inequality the $L^2$ norm of either summand of $S$ or $T$, including its indicator $\ind\{L>j\}$, is at most a constant times $\sqrt{m_jq_j}\Prob(L>j)^{1/4}$. Sum these norms up to $j_*-1$ and use \eqn{eq:reach} for the rest. The contribution at and above $j_*$ is bounded by a multiple of
\[
 \frac{M_*}{\sqrt B}\sum_{a\ge0}2^{a(1/2-r/4)} .
\]
This series converges for every fixed $r\ge3$, proving the last assertion.
\end{proof}

\subsection{Completion of the upper bounds}

Conditional on the pilot, the squared bias of $\widetilde\theta$ in \eqn{eq:point} is bounded by a multiple of $q_L^2$. Its variance and each sum $\sum_{j,i}\E\{(Z_{ji}^\pm)^2\mid\text{pilot}\}$ are bounded by a multiple of
\begin{equation}\label{eq:v}
 V=\sum_{j\le L}q_j/n_j\lesssim ST/B+m_Lq_L/B .
\end{equation}
Indeed, $n_L\gtrsim B/m_L$ and $n_j\gtrsim B\sqrt{\widehat q_j/m_j}/S$ for $j<L$, since $B_r\ge B_e/2$ and $n_*+\lfloor y\rfloor\ge y$. These inequalities give \eqn{eq:v} also for $L=0$ with its specified allocation. Lemma~\ref{lem:pilot} and the Cauchy--Schwarz inequality give $\E_H V\lesssim \mathcal S_B(H)^2/B$. The squared bias has the same bound after averaging, and projection decreases squared error.

To control length, $0\le\psi(y)\lesssim y^2$ uniformly on $|y|\le0.72$. Equation~\eqn{eq:length} and Lemma~\ref{lem:loc} bound the conditional expected length by a constant times $q_L+x/\lambda+\lambda V$. Since $b\lesssim m_L/B$, the choice \eqn{eq:lambda} gives
\[
 \lambda^{-1}\lesssim S/\sqrt B+m_L/B,\qquad
 \lambda S\lesssim\sqrt B,\qquad \lambda m_L\lesssim B .
\]
In particular $\lambda V\lesssim T/\sqrt B+q_L$. Taking expectations proves \eqn{eq:individual}. For $H\in\cH_\beta$, Lemma~\ref{lem:loc} implies $M_*\lesssim B^{2/(\beta+2)}$, by considering the first $m_j$ larger than a sufficiently large constant times this power of $B$. Thus
\[
 \frac{\mathcal S_B(H)}{\sqrt B}
 \lesssim\frac{M_*}{B}+\frac{1}{\sqrt B}\sum_{j<j_*}m_j^{(2-\beta)/4}.
\]
The sum is bounded by a multiple of $M_*^{(2-\beta)/4}$ for $\beta<2$, is of order at most $\log B$ for $\beta=2$, and remains bounded for $\beta>2$. This proves the upper bounds in Theorem~\ref{thm:main}.

If $\beta$ is given, choose $m_L$ within a factor of two of $B^{2/(\beta+2)}$, omit the pilot, set $B_e=B$, and substitute $m_j^{-\beta/2}$ for $\widehat q_j$ in the allocation. The argument with deterministic $L$ now uses $q_L\lesssim m_L/B$ and $T\lesssim S$, so the same calculation gives the stated rates. For a prespecified list and unknown exponent, take $B'=\lfloor B/(2+\lceil\log_2 B\rceil)\rfloor$. At every size $m_j\le B'$ collect $\lfloor B'/m_j\rfloor$ independent groups before any observation is revealed. The total cost is at most $B$. Given this collection, run the adaptive procedure with budget $B'$ by revealing a fresh stored count of the requested size at every step. No size can be exhausted while another request at that size remains affordable. The resulting estimate and interval have the same distribution as for the adaptive experiment at $B'$. The constants in the geometric bounds are uniform for $\beta\in[\beta_-,\beta_+]\subset(0,2)$, giving the upper bound in \eqn{eq:adapt}.

\subsection{Rate assertion in Proposition~\ref{prop:width}}

The argument uses the true second moments in \eqn{eq:lenbound} only for analysis. The pilot, $L$, $S$ and $T$ are unchanged. For $L\ge1$, $m_L\le2B_p/r$, and hence $R\asymp B$. The terminal range $b_L$ is at least $1/2$ by $\E_t W_{m_L}=1/2$, and all the ranges are bounded above. The constant $d_*$ is positive since the two binomial comparisons at count zero differ. Therefore $s_L\asymp\sqrt{m_L/B}$ for $L\ge1$ with fixed pilot fraction and $r$. At $L=0$ the sole scale is bounded above and below by positive constants. Let
\[
 P_B=\frac{1+S}{\sqrt B}+\frac{m_L}{B},\qquad
 Q_B=\frac{1+T}{\sqrt B}+q_L .
\]
The size of the terminal contribution to $A$ is $O(m_L/\sqrt B)$ for $L\ge1$ and $D=O(m_L)$. Thus $\lambda^{-1}\lesssim P_B$. By Lemma~\ref{lem:loc}, the unrounded residual sizes in \eqn{eq:lenopt} give
\[
 \lambda\sum_j\frac{a_j}{n_j-\lambda b_j}
 \le z_x\sum_j\frac{a_j\sqrt{m_j}}{\sqrt R\,s_j}
 \lesssim Q_B.
\]
The intermediate terms are bounded by a constant times $T/\sqrt B$, while the last is $O(q_L)$ for $L\ge1$. The initial term is $O(B^{-1/2})$ including the case $L=0$. The conditional variance of the point estimate before projection is consequently bounded by a multiple of $P_B Q_B$. Its conditional squared bias is $O(q_L^2)$ and the expected length given the pilot is $O(P_B+Q_B)$. The lower bound on $q_0$ implies $\mathcal S_B(H)\gtrsim1$ for large $B$, uniformly in $H$. Lemma~\ref{lem:pilot} bounds both $\|P_B\|_2$ and $\|Q_B\|_2$ by a constant times $\mathcal S_B(H)/\sqrt B$. Applying Cauchy--Schwarz proves \eqn{eq:individual} and hence the asserted rates.

\section{Lower bounds for adaptive and prespecified designs}\label{app:lower}

\subsection{Information in one group}

Let $\cL_H$ denote the law of the transcript of a procedure applied to the binomial experiment. Include the randomization of the design and pad the transcript with null requests after stopping. Conditional on any preceding history, the rule for selecting the next size is the same under the two hypotheses. Hence the chain rule for relative entropy and the budget constraint give
\begin{equation}\label{eq:chain}
 \KL(\cL_{H_+},\cL_{H_-})
 \le\E_+\sum_i\KL(P_{H_+,m_i},P_{H_-,m_i})
 \le B\sup_{1\le m\le B}\frac{\KL(P_{H_+,m},P_{H_-,m})}{m}.
\end{equation}
Null requests contribute zero. If the parameters differ by $a$ and the transcript laws have total variation distance $v_1$, assigning an estimate to the nearer parameter gives a test whose sum of error probabilities is at least $1-v_1$. On a testing error the squared estimation error is at least $a^2/4$. Thus the larger of the two squared error risks is at least $a^2(1-v_1)/8$. An interval honest under both laws contains both parameters with probability at least $1-2\alpha-v_1$ under either law, giving expected length at least $a(1-2\alpha-v_1)$. We choose constants below to make $v_1\le (1-2\alpha)/2$ by Pinsker's inequality or by bounding total variation directly.

For the distributions in \eqn{eq:perturb} let
\[
 Q_h^\pm=\tfrac12(1\pm\eta)U_h+\tfrac12(1\mp\eta)V_h,
 \qquad 0<\eta\le1/2 .
\]
Take $h\le h_0$ for a sufficiently small fixed $h_0$ so that all support points lie in a compact subinterval of $(0,1)$. The means of these distributions agree and the difference in their probabilities below $t$ is $\eta/3$. The following inequality describes their distinguishability in a group of arbitrary size.

\begin{lemma}\label{lem:shell}
Uniformly in $m,h$ and $\eta$ in the indicated ranges,
\begin{equation}\label{eq:shell}
 \KL(P_{Q_h^+,m},P_{Q_h^-,m})\lesssim\eta^2\min\{1,(mh^2)^3\}.
\end{equation}
\end{lemma}
\begin{proof}
Revealing which of $U_h,V_h$ generated the group can only increase relative entropy. Conditional on this label the laws coincide, and the label probabilities are bounded away from zero and differ by $\eta$. This proves the bound of order $\eta^2$. When $mh^2\le1$, take the product measure $P_0$ of $m$ independent Bernoulli observations of mean $t$ as a reference. Write $Z_i=(X_i-t)/v$ where $v=t(1-t)$. The likelihood for probability $t+s$ is
\begin{equation}\label{eq:prod}
 L_s=\prod_{i=1}^m(1+sZ_i)
 =\sum_{A\subseteq\{1,\ldots,m\}}s^{|A|}\prod_{i\in A}Z_i .
\end{equation}
Products indexed by different subsets are orthogonal under $P_0$, and the squared norm for a subset of size $k$ is $v^{-k}$. Write $L_U,L_V$ for the likelihoods integrated over the respective laws of $s=p-t$. The terms for subsets of sizes zero, one and two cancel, since the first two moments of the shifts agree. Since $|s|\le2h$,
\[
 \E_0(L_U-L_V)^2\le4\sum_{k=3}^m\binom{m}{k}(4h^2/v)^k
 \lesssim (mh^2)^3 ,
\]
using the exponential series on a bounded interval. For the likelihood $L_-$ under $Q_h^-$, the inequality $\log(1+sZ_i)\ge sZ_i-C_2s^2$ holds for the chosen range of shifts. Jensen's inequality and the zero mean of the shift give $\log L_-\ge-C_3mh^2$ pointwise. Since $L_+-L_-=\eta(L_U-L_V)$, dividing the squared difference by $L_-$ and integrating gives a chi-squared divergence of order at most $\eta^2(mh^2)^3$. Relative entropy is bounded by this divergence, and passing to the count preserves the bound.
\end{proof}

\subsection{Proof of the lower bounds in Theorem~\ref{thm:main}}

For $0<\beta<2$ set $h=B^{-1/(\beta+2)}$, $w=c_0h^\beta$ and $H_\pm=(1-w)\delta_1+wQ_h^\pm$. The closest perturbed point is at distance $h$ and the common atom lies outside the interval on which the margin is imposed. Thus the two laws belong to $\cH_\beta$ for sufficiently small $c_0$. Revealing whether a group was drawn from the perturbed part bounds its relative entropy by $w$ times \eqn{eq:shell}. The inequality $\min(1,z^3)\le z$ for $z\ge0$ and \eqn{eq:chain} give a bound of order $\eta^2 Bwh^2=c_0\eta^2$. Taking $\eta$ fixed and sufficiently small, the difference $w\eta/3$ gives both lower bounds.

For $\beta=2$ the separation just obtained is only of order $B^{-1/2}$. To obtain a larger separation under the same information bound, take $h_j=h_0 2^{-j}$, $0\le j\le J$, with $J$ the largest index such that $h_J^2\ge B^{-1/2}$. Put $w_j=c_0h_j^2$, use $\eta_j=c_1/(\sqrt B h_j^2)$ in $Q_{h_j}^\pm$, and set
\[
 H_\pm=\left(1-\sum_{j=0}^J w_j\right)\delta_1+\sum_{j=0}^J w_jQ_{h_j}^\pm .
\]
The weights with $h_j\le u$ sum to at most $4c_0u^2/3$, so small $c_0$ ensures both the margin and a total weight below one. Taking $0<c_1\le1/2$ keeps all $\eta_j$ admissible. Revealing the component index and applying Lemma~\ref{lem:shell} gives
\begin{equation}\label{eq:critical}
 \KL(P_{H_+,m},P_{H_-,m})
 \lesssim \frac{c_0c_1^2}{B}
   \sum_{j=0}^J h_j^{-2}\min\{1,(mh_j^2)^3\}
 \lesssim \frac{c_0c_1^2m}{B}.
\end{equation}
Indeed, the sum of $h_j^{-2}$ over $mh_j^2\ge1$ is $O(m)$ by a geometric series. The remaining terms sum to at most $m^3\sum_{h_j^2<1/m}h_j^4=O(m)$. Equation~\eqn{eq:chain} therefore bounds the total relative entropy by a constant times $c_0c_1^2$, however the group sizes are chosen. The changes in the target all have the same sign and sum to $(J+1)c_0c_1/(3\sqrt B)$. As $J+1\asymp\log B$, this proves the claimed logarithmic factor for the critical exponent.

For $\beta>2$ take laws on $\{0,1\}$ with probabilities $1/2\pm c_1/\sqrt B$ at zero. Both have zero mass within $u_0$ of the threshold. Even revealing the latent probability of each requested group gives at most $B$ independent Bernoulli observations, with total relative entropy $O(c_1^2)$ and parameter separation $2c_1/\sqrt B$. Applying the testing and interval bounds at the start of this appendix completes the proof for the classical experiment. Proposition~\ref{prop:red} transfers the argument to the quantum experiment by taking $p=F$ in the unrestricted class.

\subsection{Proof of the lower bound in Theorem~\ref{thm:adapt}}

Let $A=B/\log B$. For each integer $j$ such that $h_j=2^{-j}$ lies between $A^{-1/(\beta_-+2)}$ and $A^{-1/(\beta_++2)}$, define $\beta_j\in[\beta_-,\beta_+]$ by $Ah_j^{\beta_j+2}=1$. There are at least a positive constant times $\log B$ such indices for all sufficiently large $B$. Form $H_{j,\pm}$ as in the first case of the preceding proof with $h=h_j$ and weight $c_0h_j^{\beta_j}$. Since the range of exponents is compact, $c_0$ and $\eta$ can be held fixed throughout. With $k(z)=\min(z^2,1/z)$ for $z>0$, retaining the sum in the first inequality of \eqn{eq:chain} gives
\[
 \KL(\cL_{H_{j,+}},\cL_{H_{j,-}})
 \lesssim\frac{c_0\eta^2}{A}\E\sum_i m_i k(m_i h_j^2).
\]
For a list chosen independently of observations, the expectation on the right uses the same distribution of group sizes for every $j$. The sum of $k(mh_j^2)$ over $j$ is bounded uniformly in $m$, by summing a geometric series on either side of $mh_j^2=1$. Summing the display over $j$ gives a bound of order $c_0\eta^2B/A$. At least one relative entropy is therefore $O(c_0\eta^2)$. The separation for that pair is $c_0\eta h_j^{\beta_j}/3$, a constant times $r_{\beta_j}(A)$. Choosing the constants small and applying the same two point inequalities proves \eqn{eq:adapt} and the length assertion. The common distribution of the prespecified list is essential to the summation.

\section{Restrictions on group size}\label{app:cap}

\subsection{A bound on the number of trials per group}\label{sec:cap}

The number of independent sessions in an experiment need not be the binding constraint. For example, a preparation may remain stable for at most $M$ pairs, even if the laboratory can run many more sessions. In this situation the population distribution of the counts at size $M$ is an informative limiting experiment. Indeed, given that distribution, one can generate the count law at any smaller size by taking a random subset. For a positive integer $M$, define the largest possible discrepancy in the target at the same count law by
\[
 \Delta_M(\cH_\beta)=
 \sup\{|H_1(t-)-H_2(t-)|:H_1,H_2\in\cH_\beta,\
                         P_{H_1,M}=P_{H_2,M}\}.
\]
This quantity bounds the ambiguity left even if the count probabilities could be determined without sampling error. If the expected number of trials is small relative to what would be required to estimate moments near order $M$, the statistical error can be much larger.

\begin{theorem}\label{thm:cap}
For every fixed margin class, $\Delta_M(\cH_\beta)\asymp M^{-\beta}$. Equality of the two count laws at size $M$ is equivalent to equality of the moments through order $M$ and implies equality of transcript laws for any adaptive procedure restricted to $m_i\le M$.
\end{theorem}

The upper bound uses a polynomial approximation to the step whose discrepancy is concentrated on an interval of width $M^{-1}$, as detailed below. By contrast, the conditional mean of the bounded statistic $A_M$ changes on a scale of order $M^{-1/2}$. There is no contradiction between these resolutions. A polynomial with a rapid transition can require large coefficients when written as an expectation under the binomial count law. These coefficients have no effect on identification from known probabilities but can lead to substantial variance when the probabilities are estimated. In an experiment subject to a cap $M\ge m_0$, one may stop the pilot upon reaching the largest $m_j\le M$ and retain the conditional coverage of Proposition~\ref{prop:ci}. Theorem~\ref{thm:cap} does not imply that this particular interval is optimal as a joint function of $B$ and $M$.

An experimenter might instead choose a single replication count to use for every group and apply a more sophisticated estimator to the resulting count histogram. The following bound allows the common size to depend on $B$ and the class and permits any estimator of the resulting mixing functional. It therefore bears on the choice of design independently of the performance of the empirical proportion of classified groups.
\begin{prop}\label{prop:fixed}
If $R_B^{\rm com}$ is the infimum of the worst case root mean squared error on $\cH_\beta$ over estimators and common deterministic group sizes, then
\[
 (B\log B)^{-\beta/\{2(\beta+1)\}}\lesssim R_B^{\rm com}
 \lesssim B^{-\beta/\{2(\beta+1)\}}.
\]
\end{prop}

The bounds leave a logarithmic factor undetermined. They suffice to show a strict separation in powers of $B$ between a common replication count and the use of several counts, even when the exponent is known. For instance, at $\beta=1$ the best common size gives power $1/4$, compared with $1/3$ in Theorem~\ref{thm:main}. This comparison concerns a supremum over the class. Under the differentiability condition in Proposition~\ref{prop:bias}, a fixed size of order $B^{1/3}$ and a sample mean of the corresponding scores can give pointwise error of order $B^{-1/3}$, since the bias is then $O(m^{-1})$ and the standard deviation is $O(\sqrt{m/B})$. The margin condition with $\beta=1$ allows a discontinuous density at $t$ and provides no such cancellation. The proof below uses matching moments on a neighborhood whose width decreases with both $m$ and $B$.

\subsection{Proof of Theorem~\ref{thm:cap}}

For a group of size $M$ write $(x)_j=x(x-1)\cdots(x-j+1)$ for the falling factorial. The identity $\E_H(K)_j/(M)_j=\int p^j\dd H(p)$ recovers the moments through degree $M$. Conversely, each $b_{mk}$ with $m\le M$ is a polynomial in $p$ of degree at most $M$, so equality of these moments implies equality of all the count probabilities available to the investigator. Induction over the requested groups gives equality of the distributions of the transcripts. On the quantum subfamily in \eqn{eq:iso}, Proposition~\ref{prop:red} gives the same conclusion. An invertible affine transformation of $p$ preserves equality of moments through the specified degree.

For the upper bound, choose a fixed $s>\beta$. We first construct a polynomial $P_M$ of degree at most $M$ satisfying
\begin{equation}\label{eq:poly}
 |P_M(p)-\ind\{p<t\}|\lesssim_s(1+M|p-t|)^{-s}.
\end{equation}
Set $p=(1+\cos y)/2$ and convolve the resulting even periodic step with the kernel
\[
 K_n(z)=a_n\left(\frac{\sin(nz/2)}{\sin(z/2)}\right)^{2d},
 \qquad n=\lfloor M/d\rfloor+1 ,
\]
where $d$ is a fixed integer with $2d-1>s$ and $a_n$ makes the integral over $[-\pi,\pi]$ equal to one. Before normalization the kernel is at least a constant times $n^{2d}$ on $|z|\le1/n$, and is bounded above by a constant times $\min(n,|z|^{-1})^{2d}$ everywhere on this interval of integration. The normalized mass beyond distance $y_0$ is therefore $O((1+ny_0)^{1-2d})$. The convolution is an even trigonometric polynomial of degree $d(n-1)\le M$, so it is an algebraic polynomial in $p$. A shift that changes the value of the step must have magnitude at least $2|p-t|$, since the absolute derivative of $(1+\cos y)/2$ is bounded by $1/2$. Integrating the kernel over these shifts proves \eqn{eq:poly}.

Integrate \eqn{eq:poly} on $|p-t|\le M^{-1}$ and then on successive doubling intervals. By the margin condition the contributions are bounded by a constant times $M^{-\beta}$ and $M^{-\beta}2^{j(\beta-s)}$ on the $j$th subsequent interval within the neighborhood, with the contribution outside the neighborhood of order $M^{-s}$. These bounds are summable. The integral of the approximating polynomial agrees under any two laws with the same moments, proving the desired upper bound on their difference at the threshold.

For the reverse bound we establish a moment matching construction. For some absolute $a>0$ and every integer $k\ge1$ there are probability measures $U,V$ supported on
\begin{equation}\label{eq:gap}
 E_k=[-1,-a/k]\cup[a/k,1]
\end{equation}
with the same moments through degree $k$ and differing by at least $1/2$ in mass below zero. Indeed, suppose a polynomial $P$ of degree at most $k$ approximated the step $\ind\{x<0\}$ on $E_k$ with uniform error less than $1/4$. Its supremum in absolute value there is at most $5/4$. Bernstein's polynomial inequality gives $|P'(x)|\le2k\|P\|_{\infty,[-1,1]}$ for $|x|\le1/2$. If the full supremum is attained inside the gap, move to the nearer endpoint to obtain $\|P\|_\infty\le5/4+2a\|P\|_\infty$. Thus for $a<1/16$ the full supremum is bounded by two. The change across the gap is at most $8a$, contradicting a required change greater than $1/2$. The distance from the step to the polynomial subspace of $C(E_k)$ is consequently at least $1/4$. By the Hahn--Banach and Riesz representation theorems there is a signed measure of total variation norm one annihilating this subspace and integrating the step to at least $1/4$. Its positive and negative parts each have mass $1/2$ since the constants are annihilated. Normalizing the parts gives $U,V$.

Take $k=M$ and map these measures by $x\mapsto t+h_0x$ with $0<h_0<u_0$. Assign weight $c_0(ah_0/M)^\beta$ to each rescaled measure and the remaining weight to a common atom at one. There is no perturbed mass closer than $ah_0/M$ to $t$, so both laws obey the margin for small fixed $c_0$. The affine change and the common atom preserve equality of the first $M$ moments. The discrepancy in the target is at least $c_0(ah_0/M)^\beta/2$, as required.

\subsection{Proof of Proposition~\ref{prop:fixed}}

The common size mean of $A_m$ has bias $O(m^{-\beta/2})$ by \eqn{eq:average} and standard deviation $O(\sqrt{m/B})$. Taking $m\asymp B^{1/(\beta+1)}$ proves the upper bound. For the lower bound, the two laws supported on $\{0,1\}$ in Appendix~\ref{app:lower}, with probabilities of zero now $1/2\pm c_1\sqrt{m/B}$, give a lower bound of order $\sqrt{m/B}$ since at most $\lfloor B/m\rfloor$ independent groups are available. This suffices for $m>m_c=(B/(\log B)^\beta)^{1/(\beta+1)}$. For smaller $m$ a bound on how well two mixing distributions can be distinguished from a finite sample is needed.

Use \eqn{eq:gap} with $k=\lceil c_2\log B\rceil$ and rescale about $t$ by $h=c_3\min(1,\sqrt{k/m})$ for $0<c_3<u_0$. As above, mix each rescaled law with the same atom at one, giving the rescaled part weight $c_0(ah/k)^\beta$. Before adding the common atom, expansion \eqn{eq:prod} and moment matching bound the squared $L^2(P_0)$ distance between the two likelihoods for a group by
\[
 4\sum_{j=k+1}^m\binom mj(h^2/v)^j
 \le4\sum_{j>k}(e c_3^2/v)^j .
\]
Here $e$ is the base of the natural logarithm and the first sum is empty for $m\le k$. Choose $c_3$ sufficiently small and then $c_2$ sufficiently large so that the total variation distance for a group is $O(B^{-2})$ by Cauchy--Schwarz. Adding the common atom can only decrease the distance. For the full sample it is $O(B^{-1})$ by coupling each group. The target separation is bounded below by a positive constant times $\min(k^{-1},(mk)^{-1/2})^\beta$. For $m\le m_c$ this is at least a constant times $(B\log B)^{-\beta/\{2(\beta+1)\}}$, which proves the proposition.

\section{Proof of Theorem~\ref{thm:return}}\label{app:return}

\subsection{A construction with a deterministic limit on expenditure}

Write $\gamma=\min(\beta,3/2)$. The margin condition holds with $\gamma$ in place of $\beta$, and the rate in \eqn{eq:return} is unchanged. This reduction avoids a separate cost calculation for exponents at least two. Write $m_k=2^k$ within this appendix and let $\overline X_k$ be the mean of the first $m_k$ trials of one group. For a prescribed final index $j$, examine the group at $k=0,\ldots,j-1$ and stop at the first $k$ for which
\[
 |\overline X_k-t|>\sqrt{(j-k)/m_k}.
\]
At this time, or at $k=j$ if there is no earlier stop, report $T_j=\ind\{\overline X_k<t\}$. This is a form of sequential refinement as in \citet{broadie,gileshaji,haji}. The boundary depends on the number of doublings still available. An early error must be unlikely enough that it has a negligible effect on comparisons made at much larger sizes.

Let $\Delta=|p-t|$. Conditional on $p$, a wrong decision at $k<j$ has probability at most
$\exp\{-2m_k(\Delta+\sqrt{(j-k)/m_k})^2\}$, by bounding the event at the given look without conditioning on arrival. At the last look the corresponding bound is $e^{-2m_j\Delta^2}$. The margin condition implies $\E_H e^{-c m_k\Delta^2}\lesssim m_k^{-\gamma/2}$ for every fixed $c>0$. Integrating the bounds and summing gives
\begin{equation}\label{eq:continueerror}
 \Prob_H\{T_j\ne\ind(p<t)\}
 \lesssim\sum_{k=0}^j e^{-2(j-k)} m_k^{-\gamma/2}
 \lesssim m_j^{-\gamma/2}.
\end{equation}
To continue beyond look $k<j$, either $\Delta\le2\sqrt{(j-k)/m_k}$ or the sample mean differs from $p$ by at least $\Delta/2$. Applying the margin bound to the first event, extended to all radii by increasing its constant, and integrating the binomial tail for the second shows that the probability of continuation is at most a constant times $(1+j-k)^{\gamma/2}m_k^{-\gamma/2}$. The expected number of trials to compute $T_j$ is therefore bounded by a multiple of
\[
 1+\sum_{k<j}m_{k+1}(1+j-k)^{\gamma/2}m_k^{-\gamma/2}
 \lesssim m_j^{1-\gamma/2},
\]
where $\gamma<2$ ensures summability after division by the final power of $m_j$.

Set $D'_0=T_0$. For $j\ge1$ compute $D'_j=T_j-T_{j-1}$ using the same sequence within one fresh group, leaving the group as soon as both decisions have been obtained. Each such computation uses at most $m_j$ trials. Its expected cost is at most $c_j=K m_j^{1-\gamma/2}$, and \eqn{eq:continueerror} bounds its variance and absolute mean by $v_j=K m_j^{-\gamma/2}$, increasing the fixed class constant $K$ if necessary. Take the largest $J$ with $m_J\le B^{1/\max(1,\gamma)}$, let $S'=\sum_{j=0}^J\sqrt{v_jc_j}$ and plan independent samples of size
\[
 n'_j=\left\lceil\frac{B}{8S'}\sqrt{v_j/c_j}\right\rceil .
\]
The total expected cost is at most $B/8+\sum_{j\le J}c_j\le B/4$ for sufficiently large $B$, since the sum is $O(m_J^{1-\gamma/2})=o(B)$. The variance of the full sum of sample means is at most $8(S')^2/B$. Its bias is bounded by a multiple of $m_J^{-\gamma/2}$ by telescoping.

The expected cost calculation alone leaves open what happens on sample paths exceeding the budget. Generate the samples in increasing order of $j$. At exhaustion retain only levels for which the full planned sample has been completed. For analysis let $\overline D'_j$ and $C_j$ be the potential sample mean and total cost at level $j$ if the budget were unlimited. The last completed index $K_B$ can equal $-1$, interpreted as an empty sum. The centered part of the retained estimate has $L^2$ norm at most
\[
 \left\|\max_{-1\le l\le J}\left|\sum_{j=0}^l(\overline D'_j-\E\overline D'_j)\right|\right\|_2
 \le 2\sqrt{8}\,S'/\sqrt B
\]
by the martingale maximal inequality for the independent potential means. This bound holds even though the retained means and the expenditure are dependent. For $j\le J$ the total potential cost through $j$ is a sum of independent group costs $Y$ in $[0,m_j]$. By convexity, $\E e^{Y/m_j}\le\exp\{(e-1)\E Y/m_j\}$. Hence
\[
 \Prob(K_B<j)=\Prob\left(\sum_{i\le j} C_i>B\right)
 \le \exp\{-[1-(e-1)/4]B/m_j\}.
\]
The $L^2$ norm of the omitted sum of means is bounded by
$\sum_{j\le J}v_j\Prob(K_B<j)^{1/2}\lesssim m_J^{-\gamma/2}$, since $B/m_j\ge 2^{J-j}$. This proves the root error bound after projection. Indeed $S'\asymp\sum_{j\le J}m_j^{(1-\gamma)/2}$, which grows geometrically for $\gamma<1$, has order $\log B$ for $\gamma=1$ and remains bounded for $\gamma>1$. An interval centered at the estimate with radius a uniform root error bound divided by $\sqrt\alpha$, intersected with $[0,1]$, is honest by Chebyshev's inequality. The constant can depend on the specified class. The trivial interval for bounded $B$ suffices to extend the assertion to all budgets.

\subsection{Information in the next trial}

The lower bound permits any rule for moving among groups. We may give the investigator an extra label when a group is first drawn. Take a common background atom at one and, with probability $w_j$ for each label $j$, draw the probability of the new group from
\[
 \tfrac12(1\pm\eta_j)\delta_{t-h_j}+
 \tfrac12(1\mp\eta_j)\delta_{t+h_j}
\]
under the respective hypotheses. The label reveals the distance $h_j$ but leaves the side of the threshold unknown. Take $h_j\le h_0$ with $[t-h_0,t+h_0]\subset(0,1)$ and $0<\eta_j\le1/2$. The label law is identical under both hypotheses. Given an arbitrary observed history, let $a,b$ be the likelihoods of the observations on a group of label $j$ at $t-h_j,t+h_j$, respectively. Factors in the joint likelihood for other groups and for the sampling decisions cancel when calculating the conditional probability of the side for that group. Under the two hypotheses this probability on the left is
\[
 \pi_\pm=\frac{(1\pm\eta_j)a}{(1\pm\eta_j)a+(1\mp\eta_j)b}.
\]
The difference is $4\eta_j ab/\{(a+b)^2-\eta_j^2(a-b)^2\}\le\eta_j/(1-\eta_j^2)$. Consequently the two predictive probabilities for the next trial on this group differ by at most a constant times $\eta_j h_j$. They stay in a fixed compact subinterval of $(0,1)$, so their Bernoulli relative entropy is $O(\eta_j^2h_j^2)$. This also covers a new group by taking $a=b=1$. Background observations contribute zero. The chain rule bounds total relative entropy by $C_5 B\max_j\eta_j^2 h_j^2$, without any restriction on how often a group is revisited.

For $0<\beta<1$, one distance $h=B^{-1/2}$ with weight $c_0 h^\beta$ and a small fixed tilt $\eta$ gives separation $c_0\eta B^{-\beta/2}$. At $\beta=1$ use $h_j=h_0 2^{-j}$ down to the last distance at least $B^{-1/2}$, $w_j=c_0 h_j$ and $\eta_j=c_1/(\sqrt B h_j)$. The sum of the weights with $h_j\le u$ is at most $2c_0u$, and the constants can be chosen so that the total mass is at most one and the relative entropy is sufficiently small. The difference in target probabilities is $\sum_jw_j\eta_j\asymp B^{-1/2}\log B$. For $\beta>1$ use the endpoint laws from Appendix~\ref{app:lower}, since revisiting a group at zero or one provides no further information. The two point inequalities at the start of that appendix establish the lower bounds on root error and expected length.

\section{Comparison of quantum measurements with counts}\label{app:red}

\begin{proof}[Proof of Proposition~\ref{prop:red}]
The two measurements in Section~\ref{sec:quantum} give one direction of comparison for every preparation. For the converse, take the subfamily \eqn{eq:iso}, with $f$ drawn independently for each session. 
Given a binomial count of size $m$ with parameter $f$, assign its successes uniformly to positions among the $m$ trials. Prepare $P$ at these positions and $(I-P)/3$ elsewhere. Conditional on $f$, averaging over the count and the random ordering gives exactly $\rho_f^{\otimes m}$. The investigator can feed the resulting systems into the original quantum procedure, retaining whatever quantum memory the procedure requires. At each common history the new preparation has its required conditional law and is independent of the previous memory. Induction over requests proves equality of the final decision laws. The construction is a parameter independent randomization of the count experiment, since the distribution of the output of any specified quantum operation on the simulated systems depends only on the count and the history.

For a separable effect $E_z$ put $a_z=\tr(E_zP)$ and $b_z=\tr\{E_z(I-P)\}/3$. A normalized product vector has squared overlap at most $1/2$ with $|\phi\rangle$ by the Cauchy--Schwarz inequality. Applying this inequality to spectral decompositions of the positive tensor factors gives $2a_z\le\tr E_z$, or $a_z\le3b_z$. Since both $a_z$ and $b_z$ sum to one over the outcomes, $(a_z)_z$ and $((3b_z-a_z)/2)_z$ are probability vectors. With $p=(1+2f)/3$ one has
\[
 \tr(E_z\rho_f)=p\,a_z+(1-p)(3b_z-a_z)/2.
\]
One can therefore reproduce the next outcome by applying one of these two probability vectors to the next randomly ordered bit, even if the choice of the measurement depends on preceding outcomes. The argument applies to general outcome measures by using the same identities for measurable sets. The two simulations on the restricted family establish the reverse minimax inequalities.
\end{proof}

\clearpage
\section{Interval comparisons over the full budget range}\label{sec:grid}
R and L denote the reference and length allocations, which use a shared pilot and conditionally independent estimation samples. N denotes the normal interval on the indicated sample. There are 2,000 replicates per row, except for Uniform and Near at $2^{18}$ and $2^{26}$ with 1,000 each. The nominal level is 95\%.

\begin{table}[H]
\centering
\caption{Mean projected interval lengths and coverage probabilities. Powers of two are given in the second column.}\label{tab:all}
\footnotesize\setlength{\tabcolsep}{4pt}\renewcommand{\arraystretch}{.90}
\begin{tabular}{@{}lrrrrrrrrr@{}}
\toprule
&&\multicolumn{2}{c}{R}&\multicolumn{2}{c}{L}&\multicolumn{2}{c}{N on R}&\multicolumn{2}{c}{N on L}\\
\cmidrule(lr){3-4}\cmidrule(lr){5-6}\cmidrule(lr){7-8}\cmidrule(l){9-10}
Law&$\log_2 B$&Length&Cover&Length&Cover&Length&Cover&Length&Cover\\
\midrule
$\beta=1$ & 16 & 0.6894 & 1.0000 & 0.6082 & 1.0000 & 0.3340 & 0.9875 & 0.3684 & 0.9970 \\
 & 18 & 0.4862 & 1.0000 & 0.4148 & 1.0000 & 0.2199 & 0.9870 & 0.2382 & 0.9970 \\
 & 20 & 0.3330 & 1.0000 & 0.2753 & 1.0000 & 0.1455 & 0.9925 & 0.1555 & 0.9950 \\
 & 22 & 0.2144 & 1.0000 & 0.1803 & 1.0000 & 0.0908 & 0.9820 & 0.0998 & 0.9945 \\
 & 24 & 0.1287 & 1.0000 & 0.1108 & 1.0000 & 0.0586 & 0.9870 & 0.0638 & 0.9960 \\
 & 26 & 0.0832 & 1.0000 & 0.0721 & 1.0000 & 0.0375 & 0.9870 & 0.0413 & 0.9945 \\
\addlinespace[3pt]
$\beta=2$ & 16 & 0.4639 & 1.0000 & 0.4021 & 1.0000 & 0.1834 & 0.9820 & 0.1999 & 0.9955 \\
 & 18 & 0.2899 & 1.0000 & 0.2442 & 1.0000 & 0.1034 & 0.9795 & 0.1119 & 0.9800 \\
 & 20 & 0.1498 & 1.0000 & 0.1319 & 1.0000 & 0.0575 & 0.9775 & 0.0609 & 0.9780 \\
 & 22 & 0.0766 & 1.0000 & 0.0699 & 1.0000 & 0.0319 & 0.9795 & 0.0328 & 0.9775 \\
 & 24 & 0.0392 & 1.0000 & 0.0370 & 1.0000 & 0.0175 & 0.9735 & 0.0176 & 0.9760 \\
 & 26 & 0.0200 & 0.9995 & 0.0195 & 1.0000 & 0.0095 & 0.9710 & 0.0094 & 0.9755 \\
\addlinespace[3pt]
$\beta=3$ & 16 & 0.3753 & 1.0000 & 0.3209 & 1.0000 & 0.1329 & 0.9745 & 0.1434 & 0.9740 \\
 & 18 & 0.1904 & 1.0000 & 0.1711 & 1.0000 & 0.0727 & 0.9700 & 0.0751 & 0.9755 \\
 & 20 & 0.0907 & 1.0000 & 0.0859 & 1.0000 & 0.0395 & 0.9585 & 0.0383 & 0.9685 \\
 & 22 & 0.0449 & 1.0000 & 0.0439 & 1.0000 & 0.0214 & 0.9605 & 0.0196 & 0.9550 \\
 & 24 & 0.0221 & 1.0000 & 0.0221 & 1.0000 & 0.0113 & 0.9525 & 0.0100 & 0.9600 \\
 & 26 & 0.0104 & 0.9990 & 0.0106 & 1.0000 & 0.0059 & 0.9550 & 0.0049 & 0.9585 \\
\addlinespace[3pt]
Six values & 16 & 0.6229 & 1.0000 & 0.5447 & 1.0000 & 0.3158 & 0.9870 & 0.3526 & 0.9970 \\
 & 18 & 0.4125 & 1.0000 & 0.3707 & 1.0000 & 0.1698 & 0.9800 & 0.1968 & 0.9870 \\
 & 20 & 0.2750 & 1.0000 & 0.2359 & 1.0000 & 0.0795 & 0.9680 & 0.0982 & 0.9710 \\
 & 22 & 0.1345 & 1.0000 & 0.1212 & 1.0000 & 0.0405 & 0.9450 & 0.0487 & 0.9535 \\
 & 24 & 0.0616 & 1.0000 & 0.0590 & 1.0000 & 0.0216 & 0.9445 & 0.0240 & 0.9525 \\
 & 26 & 0.0234 & 1.0000 & 0.0252 & 1.0000 & 0.0113 & 0.9590 & 0.0112 & 0.9490 \\
\addlinespace[3pt]
Atom & 16 & 0.7092 & 1.0000 & 0.6119 & 0.9995 & 0.3678 & 0.8245 & 0.3849 & 0.9230 \\
 & 18 & 0.6387 & 1.0000 & 0.5352 & 1.0000 & 0.3387 & 0.7940 & 0.3501 & 0.9100 \\
 & 20 & 0.5780 & 0.9995 & 0.4748 & 0.9995 & 0.3123 & 0.7590 & 0.3264 & 0.8915 \\
 & 22 & 0.5665 & 0.9985 & 0.4576 & 0.9995 & 0.3061 & 0.7370 & 0.3202 & 0.8920 \\
 & 24 & 0.5586 & 0.9995 & 0.4458 & 1.0000 & 0.3005 & 0.7290 & 0.3137 & 0.8790 \\
 & 26 & 0.5558 & 0.9980 & 0.4471 & 1.0000 & 0.2959 & 0.7205 & 0.3146 & 0.8820 \\
\addlinespace[3pt]
Uniform & 18 & 0.4720 & 1.0000 & 0.3876 & 1.0000 & 0.2035 & 1.0000 & 0.2218 & 1.0000 \\
 & 22 & 0.1910 & 1.0000 & 0.1604 & 1.0000 & 0.0844 & 0.9940 & 0.0910 & 0.9985 \\
 & 26 & 0.0727 & 1.0000 & 0.0631 & 1.0000 & 0.0340 & 0.9950 & 0.0368 & 1.0000 \\
\addlinespace[3pt]
Near & 18 & 0.9933 & 1.0000 & 0.9703 & 1.0000 & 0.7648 & 1.0000 & 0.7984 & 1.0000 \\
 & 22 & 0.7358 & 1.0000 & 0.6322 & 1.0000 & 0.3115 & 0.9980 & 0.3634 & 0.9970 \\
 & 26 & 0.2299 & 1.0000 & 0.1984 & 1.0000 & 0.0600 & 0.9640 & 0.0837 & 0.9470 \\

\bottomrule
\end{tabular}
\end{table}

Coverage is computed for the latent fraction, including at the model with an atom at equality. For this law the normal approximation on the reference sample covers in a fraction $0.7205$ of experiments at $B=2^{26}$. The change of allocation improves coverage in that case, although it remains below nominal. Sampling variation of the estimated allowance $\overline W_L$ matters most when one of the population bounds is tight. The smallest realized level size in the paired study was four, so every variance estimate in the normal comparisons used at least three degrees of freedom.

\section{Budget and group size restrictions}

For an indication of the experimental scale, \citet{vanleent} report between 3,022 and 4,281 recorded entanglement events per fibre configuration and 185 to 225 accepted events per plotted data point in their Figure~3. A recorded event, an accepted pair and a session of stable operation are different units. Their counts motivate a range of budgets for sensitivity analysis but supply no estimate of a stability time or of our target. We simulated $B=2^{10},2^{12},2^{14},2^{16}$ usable pairs under the first continuous law and the six point law, with $M=32,128$ and without a cap. The capped pilot stops upon reaching the largest permitted size, and unused pilot funds are left unspent. The feasible common size rule uses $\min(M,\sqrt B)$ and the entire available budget up to integer rounding. Table~\ref{tab:small} reports these comparisons. Budgets substantially above this range in the other tables are used to investigate the behavior of the estimators as replication increases. Their interpretation requires a source that remains stable for the requested group sizes.

For $\beta=1$ at $B=4096$ without a cap, the median largest group had 64 observations. The reference estimate had root mean squared error $0.1075$ compared with $0.0833$ for a common size of 64. The mean interval lengths for the reference and length allocations were $0.9888$ and $0.9561$. Capping at 32 reduced the common size error to $0.0585$ but increased the reference error to $0.1282$. For the six point law at $B=65{,}536$, the length allocation gave a mean length of $0.5447$ without a cap and $0.8951$ with $M=32$. In the smaller experiments the intervals can span nearly the entire parameter space. These results give little support for precise estimation of an unrestricted latent fraction at such budgets. A laboratory requiring a narrow interval would need further information about the source or a less demanding target.

A finite cap stops the pilot at the largest allowed group size before auxiliary observations at that size are drawn. The estimator then uses the same reserved estimation budget as for the uncapped design. Relative to a policy that recovers unused pilot funds, this convention can be costly at a small cap. Results with $M=\infty$ mean that only the total budget limits the group size. Each capped row uses 1,000 replicates. Uncapped rows use 1,000 replicates except at $2^{16}$, where the 2,000 replicates from Appendix~\ref{sec:grid} are reused. The common size calculation uses the probability of $K/m<t$ under the indicated population to evaluate risk, with $m=\min(M,\sqrt B)$ chosen without knowledge of that population.

\begin{table}[H]
\centering
\caption{Performance at smaller budgets. The fourth column is the median terminal group size. Common gives the error of the feasible indicator. The last column is coverage of the normal approximation on R.}\label{tab:small}
\footnotesize\setlength{\tabcolsep}{3.65pt}
\begin{tabular}{@{}lrrrrrrrrr@{}}
\toprule
&&&&\multicolumn{3}{c}{RMSE}&\multicolumn{2}{c}{Mean length}&N on R\\
\cmidrule(lr){5-7}\cmidrule(lr){8-9}\cmidrule(l){10-10}
Law&$\log_2 B$&$M$&$m_L$&Common&R&L&R&L&Cover\\
\midrule
\addlinespace[2pt]
$\beta=1$ & 10 & $\infty$ & 32 & 0.0910 & 0.1364 & 0.1470 & 1.0000 & 0.9999 & 1.0000 \\
 &  & 32 & 32 & 0.0910 & 0.1373 & 0.1496 & 1.0000 & 1.0000 & 1.0000 \\
 &  & 128 & 32 & 0.0910 & 0.1402 & 0.1493 & 1.0000 & 0.9999 & 1.0000 \\
\addlinespace[2pt]
 & 12 & $\infty$ & 64 & 0.0833 & 0.1075 & 0.1068 & 0.9888 & 0.9561 & 0.9990 \\
 &  & 32 & 32 & 0.0585 & 0.1282 & 0.1306 & 0.9919 & 0.9616 & 1.0000 \\
 &  & 128 & 64 & 0.0833 & 0.1044 & 0.1093 & 0.9890 & 0.9571 & 0.9970 \\
\addlinespace[2pt]
 & 14 & $\infty$ & 256 & 0.0499 & 0.0710 & 0.0724 & 0.8547 & 0.7574 & 0.9950 \\
 &  & 32 & 32 & 0.0471 & 0.1267 & 0.1270 & 0.9749 & 0.8754 & 1.0000 \\
 &  & 128 & 128 & 0.0499 & 0.0769 & 0.0786 & 0.8232 & 0.7408 & 1.0000 \\
\addlinespace[2pt]
 & 16 & $\infty$ & 1024 & 0.0399 & 0.0490 & 0.0563 & 0.6894 & 0.6082 & 0.9875 \\
 &  & 32 & 32 & 0.0437 & 0.1262 & 0.1267 & 0.9593 & 0.8438 & 1.0000 \\
 &  & 128 & 128 & 0.0361 & 0.0729 & 0.0725 & 0.7141 & 0.6395 & 1.0000 \\
\addlinespace[2pt]
Six values & 10 & $\infty$ & 32 & 0.1238 & 0.2103 & 0.2163 & 1.0000 & 1.0000 & 1.0000 \\
 &  & 32 & 32 & 0.1238 & 0.2085 & 0.2134 & 1.0000 & 1.0000 & 0.9980 \\
 &  & 128 & 32 & 0.1238 & 0.2055 & 0.2120 & 1.0000 & 1.0000 & 1.0000 \\
\addlinespace[2pt]
 & 12 & $\infty$ & 64 & 0.1165 & 0.1591 & 0.1616 & 0.9964 & 0.9851 & 0.9960 \\
 &  & 32 & 32 & 0.1039 & 0.2021 & 0.2039 & 0.9984 & 0.9887 & 1.0000 \\
 &  & 128 & 64 & 0.1165 & 0.1562 & 0.1580 & 0.9963 & 0.9846 & 1.0000 \\
\addlinespace[2pt]
 & 14 & $\infty$ & 256 & 0.0597 & 0.0896 & 0.0935 & 0.8753 & 0.7782 & 0.9990 \\
 &  & 32 & 32 & 0.0982 & 0.2017 & 0.2009 & 0.9978 & 0.9253 & 1.0000 \\
 &  & 128 & 128 & 0.0597 & 0.1216 & 0.1233 & 0.9020 & 0.7977 & 1.0000 \\
\addlinespace[2pt]
 & 16 & $\infty$ & 1024 & 0.0435 & 0.0500 & 0.0559 & 0.6229 & 0.5447 & 0.9870 \\
 &  & 32 & 32 & 0.0968 & 0.2014 & 0.2011 & 0.9991 & 0.8951 & 1.0000 \\
 &  & 128 & 128 & 0.0508 & 0.1178 & 0.1171 & 0.7879 & 0.6972 & 1.0000 \\

\bottomrule
\end{tabular}
\end{table}

\section{Sensitivity to pilot and interval parameters}

To examine the dependence on the pilot we varied $r$ over $3,6,12$ at the default pilot fraction and the fraction over $1/12,1/6,1/4$ at $r=6$. At $B=2^{22}$ and $\beta=1$, increasing $r$ from 3 to 12 reduced mean length under \eqn{eq:lenopt} from $0.2023$ to $0.1622$. Increasing the pilot fraction from $1/12$ to $1/4$ increased it from $0.1603$ to $0.1907$. For the population concentrated near the threshold, the intermediate choice $r=6$ gave shorter intervals than either extreme, while $r=12$ gave a lower root mean squared error. Varying the three constants in \eqn{eq:lambda} one at a time on the same observations showed that the constraint on the largest observation was usually decisive in these comparisons. Tables~\ref{tab:pilots} and~\ref{tab:coeffs} give the results. The constants in \eqn{eq:lambda} have no role in \eqn{eq:lenopt}.

Let $g=B_p/B$ up to rounding. We varied $r$ at $g=1/6$ and $g$ at $r=6$, with independent random streams for different configurations. At $B=2^{22}$ there were 2,000 replicates for the reference pilot and 1,000 per alternative. The finite sample intervals on both allocations covered in all these experiments. The effect of a pilot change on the terminal size can be substantial even if the target probability is unchanged. For the uniform distribution a smaller pilot fraction reduced length, while the same change had a smaller effect in the opposite direction for the discrete distribution concentrated near the threshold.

\begin{table}[H]
\centering
\caption{Pilot sensitivity at $B=2^{22}$. The column headed $m_L$ reports a median. Normal uses the reference sample.}\label{tab:pilots}
\footnotesize\setlength{\tabcolsep}{3.3pt}
\begin{tabular}{@{}lrrrrrrrrr@{}}
\toprule
&&&&\multicolumn{2}{c}{RMSE}&\multicolumn{2}{c}{Length}&\multicolumn{2}{c}{Normal}\\
\cmidrule(lr){5-6}\cmidrule(lr){7-8}\cmidrule(l){9-10}
Law&$r$&$g$&$m_L$&R&L&R&L&Length&Cover\\
\midrule
$\beta=1$ & 6 & 1/6 & 16384 & 0.0138 & 0.0162 & 0.2144 & 0.1803 & 0.0908 & 0.9820 \\
 & 3 & 1/6 & 16384 & 0.0144 & 0.0174 & 0.2790 & 0.2023 & 0.0887 & 0.9820 \\
 & 12 & 1/6 & 8192 & 0.0137 & 0.0150 & 0.1782 & 0.1622 & 0.1007 & 0.9960 \\
 & 6 & 1/12 & 8192 & 0.0138 & 0.0148 & 0.1692 & 0.1603 & 0.0964 & 0.9980 \\
 & 6 & 1/4 & 16384 & 0.0141 & 0.0159 & 0.2472 & 0.1907 & 0.0908 & 0.9780 \\
\addlinespace[4pt]
Uniform & 6 & 1/6 & 16384 & 0.0103 & 0.0125 & 0.1910 & 0.1604 & 0.0844 & 0.9940 \\
 & 3 & 1/6 & 16384 & 0.0120 & 0.0147 & 0.2481 & 0.1804 & 0.0808 & 0.9830 \\
 & 12 & 1/6 & 8192 & 0.0091 & 0.0103 & 0.1600 & 0.1491 & 0.0893 & 0.9990 \\
 & 6 & 1/12 & 8192 & 0.0085 & 0.0102 & 0.1546 & 0.1449 & 0.0888 & 0.9990 \\
 & 6 & 1/4 & 16384 & 0.0118 & 0.0144 & 0.2236 & 0.1725 & 0.0818 & 0.9890 \\
\addlinespace[4pt]
Near & 6 & 1/6 & 65536 & 0.0378 & 0.0529 & 0.7358 & 0.6322 & 0.3115 & 0.9980 \\
 & 3 & 1/6 & 131072 & 0.0426 & 0.0643 & 0.8864 & 0.6824 & 0.2366 & 0.9780 \\
 & 12 & 1/6 & 32768 & 0.0283 & 0.0361 & 0.7188 & 0.6631 & 0.4335 & 1.0000 \\
 & 6 & 1/12 & 32768 & 0.0270 & 0.0353 & 0.7022 & 0.6487 & 0.4351 & 1.0000 \\
 & 6 & 1/4 & 65536 & 0.0408 & 0.0569 & 0.7770 & 0.6353 & 0.2861 & 0.9920 \\

\bottomrule
\end{tabular}
\end{table}

For the reference allocation let $\lambda=\min\{\kappa/b,\sqrt{2x}/(aS/\sqrt B+d m_L/B)\}$. We recomputed both endpoints on the same 2,000 replicates per population for each triple in Table~\ref{tab:coeffs}. The first term in the minimum constrains the logarithms at the largest possible individual contribution. Altering either denominator coefficient separately over the specified ranges made no difference in these runs. The conclusion is local to the designs examined. For example, $S$ can be large relative to $m_L/\sqrt B$ if many groups close to the threshold were observed early and the pilot ended at a modest size. The second term in the minimum is also needed to control the length in the rate argument.

\begin{table}[H]
\centering
\caption{One coefficient changed at a time at $B=2^{22}$, $r=6$ and $g=1/6$. Each pair gives mean length and coverage.}\label{tab:coeffs}
\footnotesize\setlength{\tabcolsep}{5pt}
\begin{tabular}{@{}rrrrrrrrr@{}}
\toprule
&&&\multicolumn{2}{c}{$\beta=1$}&\multicolumn{2}{c}{Uniform}&\multicolumn{2}{c}{Near}\\
\cmidrule(lr){4-5}\cmidrule(lr){6-7}\cmidrule(l){8-9}
$\kappa$&$a$&$d$&Length&Cover&Length&Cover&Length&Cover\\
\midrule
0.72 & 0.09 & 5 & 0.2144 & 1.0000 & 0.1910 & 1.0000 & 0.7358 & 1.0000 \\
0.5 & 0.09 & 5 & 0.2630 & 1.0000 & 0.2330 & 1.0000 & 0.8509 & 1.0000 \\
0.9 & 0.09 & 5 & 0.2048 & 1.0000 & 0.1832 & 1.0000 & 0.6815 & 1.0000 \\
0.72 & 0.045 & 5 & 0.2144 & 1.0000 & 0.1910 & 1.0000 & 0.7358 & 1.0000 \\
0.72 & 0.18 & 5 & 0.2144 & 1.0000 & 0.1910 & 1.0000 & 0.7358 & 1.0000 \\
0.72 & 0.09 & 2.5 & 0.2144 & 1.0000 & 0.1910 & 1.0000 & 0.7358 & 1.0000 \\
0.72 & 0.09 & 10 & 0.2144 & 1.0000 & 0.1910 & 1.0000 & 0.7358 & 1.0000 \\

\bottomrule
\end{tabular}
\end{table}

\Needspace{12\baselineskip}\section{Decomposing the reference length}\label{sec:decomp}
These experiments use the two populations with matched distributions of $|p-t|$ in Appendix~\ref{sec:equal}. Their streams are independent of the paired comparisons. The adjustment, the penalty and the remainder sum to the raw interval length in \eqn{eq:length}. Projection can reduce the length considerably for a small budget. The reported reduction is calculated separately on each realization before averaging. All values in the table refer to the reference allocation.

\begin{table}[H]
\centering
\caption{Effect of the pilot stopping rule on estimation and interval length. Each row uses 2,000 additional experiments. The three contributions to length in \eqn{eq:length} are averaged before projection, with $R$ denoting the sum of the logarithmic remainders divided by $\lambda$. Loss is the mean reduction due to projection. Length is measured after projection.}\label{tab:length}
\footnotesize
\setlength{\tabcolsep}{3.9pt}
\begin{tabular}{@{}lrrrrrrrrr@{}}
\toprule
Densities & $\log_2 B$ & $r$ & Bias & RMSE & $2\overline W_L$ & $2x/\lambda$ & $R$ & Loss & Length\\
\midrule
Unequal & 18 & 6 & $0.0204$ & $0.0312$ & $0.1258$ & $0.3083$ & $0.0724$ & $0.0193$ & $0.4871$ \\
 & 22 & 3 & $0.0061$ & $0.0139$ & $0.0387$ & $0.2216$ & $0.0234$ & $0.0006$ & $0.2832$ \\
 & 22 & 6 & $0.0080$ & $0.0136$ & $0.0472$ & $0.1369$ & $0.0285$ & $0.0000$ & $0.2126$ \\
 & 22 & 12 & $0.0102$ & $0.0139$ & $0.0630$ & $0.0748$ & $0.0377$ & $0.0000$ & $0.1755$ \\
 & 26 & 6 & $0.0033$ & $0.0055$ & $0.0201$ & $0.0513$ & $0.0123$ & $0.0000$ & $0.0837$ \\
\addlinespace[3pt]
Equal & 18 & 6 & $-0.0006$ & $0.0241$ & $0.1249$ & $0.3073$ & $0.0717$ & $0.0253$ & $0.4786$ \\
 & 22 & 3 & $-0.0000$ & $0.0123$ & $0.0380$ & $0.2177$ & $0.0232$ & $0.0004$ & $0.2785$ \\
 & 22 & 6 & $-0.0001$ & $0.0112$ & $0.0482$ & $0.1377$ & $0.0292$ & $0.0000$ & $0.2151$ \\
 & 22 & 12 & $-0.0005$ & $0.0090$ & $0.0637$ & $0.0750$ & $0.0378$ & $0.0000$ & $0.1766$ \\
 & 26 & 6 & $-0.0001$ & $0.0046$ & $0.0202$ & $0.0519$ & $0.0124$ & $0.0000$ & $0.0845$ \\

\bottomrule
\end{tabular}
\end{table}

At $B=2^{22}$ and $r=6$ the point estimates had biases $0.00800$ and $-0.00013$, with Monte Carlo standard errors $0.00024$ and $0.00025$. In comparison, the mean lengths in Table~\ref{tab:length} were $0.2126$ and $0.2151$, each with Monte Carlo standard error about $0.0011$. In the first population the mean contribution of $2\overline W_L$ was $0.0472$. The term $2x/\lambda$ contributed $0.1369$, or about 64\% of the mean length before projection. A refinement addressing only the bound on the terminal bias would leave most of the length in this example. The calculation also explains why a low bias in a simulation is a poor guide to how short the reported interval will be.

The pilot provides one way to alter the relative contributions. Increasing $r$ at a fixed pilot budget tends to reduce the largest replication count and to increase the minimum number of groups at each size. For unequal densities and $B=2^{22}$, changing $r$ from 3 to 12 increased the mean terminal adjustment from $0.0387$ to $0.0630$ but reduced the mean of $2x/\lambda$ from $0.2216$ to $0.0748$. Mean length fell from $0.2832$ to $0.1755$, at the cost of increasing the bias from $0.0061$ to $0.0102$. The root mean squared errors at these two choices were nearly identical. For equal densities the bias was small for all three choices, and the larger value of $r$ reduced the root mean squared error as well. All 20,000 intervals contained the target value $1/4$. The results leave considerable scope for improving the choice of $\lambda$ and the allocation for interval estimation, and provide little basis for selecting a universally preferable value of $r$.

\Needspace{12\baselineskip}\section{Calibration uncertainty}\label{sec:cal}

The equivalence in Proposition~\ref{prop:red} uses a known relation between the fidelity and the success probability. Suppose now that only binary pass records are available from the local measurement. For each session let $p'$ be its actual probability of passing the recorded test. We allow an arbitrary joint distribution of $(F,p')$ subject to
\begin{equation}\label{eq:cal}
 |p'-(1+2F)/3|\le\varepsilon\quad\text{almost surely}.
\end{equation}
Sessions remain independent and identically distributed, with independent Bernoulli trials of mean $p'$ conditional on the session. The tolerance is known, but the error can vary across sessions and can be associated with $F$. There are no independent calibration records. Write $\G_\beta$ for the analogue of \eqn{eq:margin} on the fidelity scale with threshold $\tau$ and constants $C,u_0$, and put $t=(1+2\tau)/3$.

\begin{theorem}\label{thm:cal}
Fix $\varepsilon_0>0$ with $3\varepsilon_0<u_0$ and $0<t-\varepsilon_0<t+\varepsilon_0<1$. Uniformly over $0\le\varepsilon\le\varepsilon_0$, the minimax root error and minimax honest expected length for $G(\tau-)$ under \eqn{eq:cal} and $G\in\G_\beta$ have order
\[
 r_\beta(B)+\varepsilon^\beta .
\]
The upper bounds are attainable without the margin parameters, with coverage for every law satisfying \eqn{eq:cal}.
\end{theorem}

To construct the interval put $H'(a)=\Prob(p'<a)$, where the prime indicates the distribution of the recorded probability, and note that
\begin{equation}\label{eq:sand}
 H'(t-\varepsilon)\le G(\tau-)\le H'(t+\varepsilon).
\end{equation}
Allocate $\lfloor B/2\rfloor$ trials to each of two independent runs, one at each threshold in \eqn{eq:sand}. Use the lower endpoint from the first run and the upper endpoint from the second, both with $x=\log(2/\alpha)$. If they cross, report their midpoint as a singleton. The two one-sided guarantees in Proposition~\ref{prop:ci} suffice for coverage, and averaging the point estimates gives an estimator of $G(\tau-)$. The two runs permit different allocations when there is more mass near one threshold than the other. A common pilot and the same independent estimation sample could also be used for both thresholds if only coverage were required. The proof below establishes the rate for this construction, even when the recorded probability has positive mass at either threshold.

On the fidelity scale, an uncertainty of $0.005$ in the conditional probability of passing corresponds to an uncertainty of $0.0075$ in the inferred fidelity. With a positive density near the target, the resulting ambiguity in a population fraction depends on that density. This dependence is important in comparing devices whose calibration tolerances are similar but whose fidelities concentrate to different degrees around the specification. The lower bound in Theorem~\ref{thm:cal} uses two preparation laws that give exactly the same distribution of recorded bits. A trusted additional measurement or an independent calibration experiment could distinguish those laws, so the lower bound is specific to the stated observation scheme.

\begin{proof}[Proof of Theorem~\ref{thm:cal}]
In \eqn{eq:sand} the difference of the bounding probabilities is at most $C(3\varepsilon)^\beta$, because $|p'-t|\le\varepsilon$ implies $|F-\tau|\le3\varepsilon$. At $\varepsilon=0$ the difference is zero directly. If the two one-sided bounds in Appendix~\ref{sec:cal} hold, their endpoints are in the correct order and contain the target. Proposition~\ref{prop:ci} assigns each failure probability at most $\alpha/2$ irrespective of the margin. Thus the rule for crossed endpoints preserves the coverage assertion.

For either threshold let $q_j$ refer to the actual recorded probability and put $\delta=\varepsilon^\beta$. We claim that $q_j\lesssim m_j^{-\beta/2}+\delta$. The mass on $|F-\tau|\le6\varepsilon$ is $O(\delta)$, enlarging the constant if $6\varepsilon>u_0$. Outside this set, $|p'-(t\pm\varepsilon)|\ge |F-\tau|/3$ by \eqn{eq:cal}. Apply \eqn{eq:kernel} and integrate using the margin on the fidelity scale. This proves the claim even when $p'$ has an atom at the threshold. Taking the budget of each run to be $B_1=\lfloor B/2\rfloor$, it follows that $M_*\lesssim B_1^{2/(\beta+2)}+B_1\delta$ for each run.

To bound \eqn{eq:individual}, set $M_0'=B_1^{2/(\beta+2)}$ and split the sum in \eqn{eq:oracle} at $M_0'$. Below this size the contribution from $m_j^{-\beta/2}$ to $\mathcal S_{B_1}/\sqrt{B_1}$ is $O(r_\beta(B_1))$ by Appendix~\ref{app:upper}. The contribution of $\delta$ is $O(\sqrt{\delta M_*/B_1})$ by a geometric sum. For the remaining sizes $m_j^{-\beta/2}\le B_1^{-\beta/(\beta+2)}$, so the sum after division by $\sqrt{B_1}$ is at most a constant times
\[
 \sqrt{\{B_1^{-\beta/(\beta+2)}+\delta\}M_*/B_1}.
\]
Both terms and $M_*/B_1$ are $O(r_\beta(B)+\delta)$. This bounds the root error and expected length for estimating each of the recorded probabilities. The root error for the average of the two estimates follows by the triangle inequality and the bound on the gap in \eqn{eq:sand}. Each endpoint differs from its own target in expected absolute value by at most the expected interval length plus the root error, since the interval contains its point estimate. The positive part of the difference of the selected endpoints is therefore bounded in expectation by the same order.

The exact calibration submodel already gives the lower bound $r_\beta(B)$ by Proposition~\ref{prop:red} and Theorem~\ref{thm:main}. For $\varepsilon>0$ put mass $c_0\varepsilon^\beta$ at $(F,p')=(\tau-\varepsilon,t)$ in one law and at $(\tau+\varepsilon,t)$ in the other. Place all remaining mass at $(1,1)$ in both. These laws satisfy \eqn{eq:cal} and the margin for small fixed $c_0$. Their observations have identical distributions at every replication count, while their targets differ by $c_0\varepsilon^\beta$. The two point argument of Appendix~\ref{app:lower} gives the second lower bound. The maximum of the two bounds is at least half their sum.
\end{proof}

\Needspace{12\baselineskip}\section{Estimating the fraction of entangled preparations}\label{sec:ppt}

A preparation orthogonal to the target Bell state may itself be maximally entangled. Thus changing the scientific question from compliance with a target fidelity to the presence of entanglement entails a change in the measurement and the statistic. Let $\rho^{T_2}$ denote partial transposition on the second tensor factor in a product basis and set $s(\rho)=\lambda_{\min}(\rho^{T_2})$. For two qubits the partial transpose criterion \citep{peres,horodecki} gives $\theta_{\rm ent}=\Prob_\Pi\{s(\rho)<0\}$ as the proportion of entangled sessions. A scalar pass measurement specific to $P$ will generally discard information needed for this target. One can instead estimate $s$ by linear reconstruction from local Pauli measurements followed by evaluation of the smallest eigenvalue.

\begin{cor}\label{cor:ent}
If $\Prob_\Pi(|s(\rho)|\le u)\le Cu^\beta$ for $0<u\le u_0<1/2$, the minimax root error and honest expected length for $\theta_{\rm ent}$ have order $r_\beta(B)$. A local design independent of the margin parameters attains these orders with coverage over all laws of the two-qubit states. The lower bound for uniform adaptation in Theorem~\ref{thm:adapt} also applies.
\end{cor}

For the lower bound the family \eqn{eq:iso} crosses the boundary of the set of separable states at $f=1/2$. In a neighborhood of that point the smallest eigenvalue is $1/2-f$, so the same local alternatives apply with the direction of the inequality reversed. The upper bound requires a different construction of the conditional bounds in Lemma~\ref{lem:bounds}. The proof below obtains them from an exponential deviation inequality for the reconstructed eigenvalue. The inequality does not require a simple eigenvalue at the boundary or a differentiable eigenvalue map. Its constants are conservative, and the corollary concerns rates for fixed dimension. The numerical experiments in Section~\ref{sec:num} evaluate the sharper binomial construction for fidelity.

\begin{proof}[Proof of Corollary~\ref{cor:ent}]
For $\rho_f$ in \eqn{eq:iso}, $P^{T_2}$ is half the operator that interchanges the two factors. Its eigenspaces are the symmetric and antisymmetric subspaces. Consequently the eigenvalues of $\rho_f^{T_2}$ are $1/2-f$ once and $(1+2f)/6$ three times. Near $f=1/2$ we have $s(\rho_f)=1/2-f$, so the alternatives in Appendix~\ref{app:lower} apply with the sign of the target difference reversed. Use $f=1$ for the common background, since $|s(\rho_1)|=1/2>u_0$. For the parametric lower bound take a second point $f=1/2-d$ with $0<d<\min(u_0,1/8)$. Give this point weight $w\pm c_1/\sqrt B$, where $0<w<\min(1/2,Cd^\beta/2)$. The remaining weight is at $f=1$. For large $B$ both laws meet the margin and revealing the group labels again bounds total relative entropy by a constant times $c_1^2$.

For the upper bound, let $P_1,\ldots,P_{15}$ denote the nonidentity tensor products of two matrices from $\{I,X,Y,Z\}$, and write $\rho=(I+\sum_l a_lP_l)/4$ with $a_l=\tr(\rho P_l)$. Cycle through these 15 settings, measuring the two factors locally and using the product of their outcomes, with a constant outcome of one for an identity factor. Estimate $a_l$ by its sample average and form the Hermitian linear reconstruction $\widehat\rho_m$. Set $\widehat s_m=\lambda_{\min}(\widehat\rho_m^{T_2})$. For $m\ge30$, each coefficient has at least $m/30$ observations. Orthogonality of the Pauli products and invariance of the Frobenius norm under partial transpose imply
\[
 |\widehat s_m-s|\le\|\widehat\rho_m^{T_2}-\rho^{T_2}\|_{\rm F}
 \le\frac{\sqrt{15}}{2}\max_l|\widehat a_l-a_l|.
\]
Hoeffding's inequality for observations of range two and a union bound give
\begin{equation}\label{eq:conc}
 \Prob_\rho(|\widehat s_m-s|\ge y)\le K_0e^{-cmy^2},\qquad
 K_0=30,\quad c=1/225,\quad y>0 .
\end{equation}
No positivity constraint on the reconstructed matrix is needed for this bound.

The variance of each coefficient estimate is at most $30/m$. Consequently the matrix error gives a useful bound on the second moment without integrating the union bound,
\[
 m\E_\rho(\widehat s_m-s)^2\le
 m\E_\rho\|\widehat\rho_m-\rho\|_{\rm F}^2
 =\frac m4\sum_{l=1}^{15}\var_\rho(\widehat a_l)\le 225/2=:C_0 .
\]
Take $A_m=\ind\{\widehat s_m<0\}$, $a=c/4$ and
\begin{equation}\label{eq:esharp}
 W_m=\sqrt{K_0}\exp(2aC_0)\exp(-am\widehat s_m^2)
     =\sqrt{30}\exp(1/4)\exp(-m\widehat s_m^2/900).
\end{equation}
Since $\widehat s_m^2\le 2s^2+2(\widehat s_m-s)^2$, Jensen's inequality gives
\[
 \E_\rho W_m\ge\sqrt{K_0}\exp(-cm s^2/2)
 \ge\min\{1,K_0\exp(-cm s^2)\}.
\]
The last minimum bounds the probability of a wrong classification by \eqn{eq:conc} and the trivial probability bound, also at $s=0$. This proves the inequalities \eqn{eq:bracket} with the new scores and target $\ind\{s<0\}$. In particular the prefactor in \eqn{eq:esharp} is about $7.03$. The adjustment falls below one only when $m\widehat s_m^2>900\log(\sqrt{30}\,e^{1/4})\simeq1{,}756$. This explains the practical limitation of the construction even with the improved constant.

For $0<b_0\le a$ the same argument gives
\[
 e^{-2b_0C_0}e^{-2b_0ms^2}
 \le \E_\rho e^{-b_0m\widehat s_m^2}
 \le C_4 e^{-b_0m s^2/2}.
\]
The lower bound uses the same Jensen argument. The upper bound uses $\widehat s_m^2\ge s^2/2-(\widehat s_m-s)^2$ and integrates the tail in \eqn{eq:conc}.

Use $m_j=32\cdot4^j$, and replace the probability of an auxiliary success in the pilot by $\exp(-b_0m_j\widehat s_{m_j}^2)$ with $b_0=a/4$. The last display implies $q_j\lesssim q_i$ for $j>i$ since $m_j\ge4m_i$. For the correction at size $m_j$, subtract the indicator computed on the first quarter of the same group. The cycle of measurement settings starts afresh for each group, so this quarter has the required law at $m_{j-1}$. The error probability of the smaller comparison is at most $K_0e^{-cm_js^2/4}$ and the conditional mean of $W_{m_j}$ is at most a constant times $e^{-am_js^2/2}$. Both are bounded by a constant times the conditional probability of a pilot success. All scores are bounded by fixed constants, so the second moment inequalities in \eqn{eq:loc} follow. Integrating the exponential upper bound gives $q_j\lesssim m_j^{-\beta/2}$.

The proof of Lemma~\ref{lem:pilot} applies with ratio four in the geometric sums. Completion of the preceding level requires $rm_L/4\le B_p$, so the base allocation is feasible for $r=6$. In \eqn{eq:lambda} one can bound $b$ from above by $(2+\sqrt{K_0}\,e^{2aC_0})/\min_j n_j$. Proposition~\ref{prop:ci} and the variance and length bounds in Appendix~\ref{app:upper} now apply. This construction establishes the rates, although the constants in the bound on $W_m$ make it unsuitable for precise numerical work at moderate budgets.
\end{proof}

\end{document}